\documentclass[11pt,a4paper]{article}
\usepackage[margin=27mm,headheight=15pt,headsep=7mm,footskip=11mm]{geometry}
\usepackage{iftex}
\ifPDFTeX\else\usepackage{fontspec}\fi
\usepackage{amsmath,amssymb,amsthm,mathtools,booktabs,enumitem,fancyhdr,xcolor}
\definecolor{ink}{RGB}{25,65,89}
\usepackage[colorlinks,linkcolor=ink,citecolor=ink,urlcolor=ink,bookmarksnumbered=true]{hyperref}
\hypersetup{pdftitle={Free multiplicities on graphic arrangements and free cones over their deformations},pdfauthor={Ruimei Gao and Mingxia Wang}}
\setlist{itemsep=2pt,topsep=5pt,parsep=0pt,leftmargin=2em}
\numberwithin{equation}{section}
\newtheorem{theorem}{Theorem}[section]
\newtheorem{lemma}[theorem]{Lemma}
\newtheorem{corollary}[theorem]{Corollary}
\theoremstyle{definition}
\newtheorem{definition}{Definition}
\newtheorem{example}[theorem]{Example}
\newtheorem{remark}[theorem]{Remark}
\newcommand{\K}{\mathbb K}
\newcommand{\Z}{\mathbb Z}
\newcommand{\A}{\mathcal A}
\newcommand{\B}{\mathcal B}
\newcommand{\G}{\mathcal G}
\newcommand{\LL}{\mathcal L}
\newcommand{\OO}{\mathcal O}
\newcommand{\PP}{\mathbb P}
\newcommand{\cA}{\mathbf c}
\newcommand{\eps}{\varepsilon}

\newcommand{\Shi}{\operatorname{Shi}}
\newcommand{\Lin}{\operatorname{Lin}}
\newcommand{\Braid}{\operatorname{Braid}}
\DeclareMathOperator{\Der}{Der}
\DeclareMathOperator{\Sym}{Sym}
\DeclareMathOperator{\DV}{DV}
\DeclareMathOperator{\Ext}{Ext}
\DeclareMathOperator{\htp}{ht}
\DeclareMathOperator{\coker}{coker}
\newcommand{\partproof}[1]{\par\smallskip\noindent\emph{#1.}\enspace}
\newcommand{\claim}[1]{\par\smallskip\noindent\textbf{Claim #1.}\enspace}
\newcommand{\subproof}{\par\noindent\emph{Proof of the claim.}\enspace}
\newcommand{\preprint}[1]{\href{https://arxiv.org/abs/#1}{arXiv:#1}}
\newcommand{\doi}[1]{\href{https://doi.org/#1}{\nolinkurl{#1}}}
\title{\vspace{-12mm}\LARGE\bfseries Free multiplicities on graphic arrangements\\ and free cones over their deformations}
\author{Ruimei Gao, Mingxia Wang\\[5pt]
  \small\itshape School of Mathematics and Statistics, Changchun University of Science and Technology,\\[-1pt]
  \small\itshape 130022, Changchun, China}
\date{}
\begin{document}
\maketitle
\vspace{-6mm}

\begin{abstract}
We prove DiPasquale's conjecture on free multiplicities of the braid arrangement. Every free positive multiplicity on the braid arrangement outside the balanced cone has a free vertex. For an arbitrary graphic multiarrangement we give a criterion for freeness in terms of successive contractions of a weighted graph. The contractions determine the exponents. We show that every free graphic multiarrangement is inductively free. We also characterize the free cones over deformations of graphic arrangements with arbitrary finite sets of translates. These include all subarrangements of the extended Shi arrangement of type $A_{\ell-1}$.
\end{abstract}


\section{Introduction}

Let $V$ be an $\ell$-dimensional vector space over a field $\K$ of characteristic zero, with $\ell\ge2$. Let $x_1,\ldots,x_\ell$ be a basis for $V^*$ and put $S:=\Sym(V^*)=\K[x_1,\ldots,x_\ell]$. For a simple graph $F$ on $[\ell]:=\{1,\ldots,\ell\}$ with edge set $E(F)$, the \emph{graphic arrangement} is
$$
 \A_0(F):=\{\ker(x_i-x_j)\mid ij\in E(F)\},
$$
where $ij$ denotes the pair $\{i,j\}$. For the complete graph $K_\ell$ this is the \emph{braid arrangement}. The arrangement $\A_0(F)$ is free if and only if $F$ is chordal \cite[Theorem 3.3]{ER}. Assigning a positive integer $m_{ij}$ to each edge, we ask
\begin{quote}\itshape
For which multiplicities $m$ is the graphic multiarrangement $(\A_0(F),m)$ free?
\end{quote}

Our question arose from the extended Shi arrangement of type $A_{\ell-1}$. Its hyperplanes are $x_i-x_j=r$ with $i<j$ and $r\in[1-k,k]$, where $k$ is a positive integer and $[a,b]:=\{r\in\Z\mid a\le r\le b\}$. Put $m_{ij}=0$ on nonedges and choose $k$ so that $2k\ge\max_{i<j}m_{ij}$. For each pair $i<j$ retain any $m_{ij}$ of the $2k$ hyperplanes. The Ziegler restriction of the cone over this subarrangement to the hyperplane at infinity is precisely $(\A_0(F),m)$. Theorem~\ref{thm:main} determines which choices of translates give a free cone.

Let $\A$ be a finite set of linear hyperplanes in $V$, each given by $H=\ker\alpha_H$ with $\alpha_H\in V^*$. Write $\partial_i=\partial/\partial x_i$ and let $\Der_\K(S)=\bigoplus_{i=1}^{\ell}S\partial_i$ be the module of $\K$-linear derivations of $S$. For $m:\A\to\Z_{\ge0}$ put
$$
 D(\A,m):=\{\theta\in\Der_\K(S)\mid\theta(\alpha_H)\in S\alpha_H^{m(H)}\text{ for all }H\in\A\}.
$$
We omit hyperplanes of multiplicity zero. The multiarrangement $(\A,m)$ is \emph{free} if $D(\A,m)$ is a free $S$-module \cite{Ziegler}. A nonzero derivation is homogeneous of degree $d$ if all its nonzero coefficients are homogeneous of degree $d$. The degrees of a homogeneous basis, when it exists, form the multiset $\exp(\A,m)$ of \emph{exponents}. Their sum is $|m|:=\sum_Hm(H)$ \cite{Ziegler}. For $m\equiv1$ write $D(\A)$ and $\exp(\A)$. We retain the common translation direction for graphic arrangements. Write $\uplus$ for multiset union and $d^s$ for $s$ copies of $d$.

\subsection{The braid arrangement}

Let $I$ be a finite set of integers and $K_I$ the complete graph on $I$. A \emph{weight} on $I$ is a symmetric matrix $m=(m_{ij})$ of nonnegative integers with zero diagonal. Its \emph{support} $F$ has edges $ij$ with $m_{ij}>0$. Using coordinates indexed by $I$, we say that $m$ is free if $(\A_0(F),m)$ is free and write $\exp(m)$ for its exponents. For $U\subseteq I$ denote the induced graph and weight by $F[U]$ and $m|_U$. A positive multiplicity on $K_I$ has $m_{ij}>0$ whenever $i\ne j$.

Write $N_F(v)$ for the neighbors of $v$ and $N_F[v]=N_F(v)\cup\{v\}$. A vertex $v$ is \emph{simplicial} if $N_F(v)$ is a clique. A graph is \emph{chordal} if it has no induced cycle of length at least four. Equivalently, it admits a \emph{perfect elimination order}, in which each vertex is simplicial when deleted. By Stanley \cite[Proposition 2.8]{Stanley} this condition is equivalent to supersolvability of the intersection lattice of $\A_0(F)$. A simplicial vertex $v$ is a \emph{free vertex} of $m$ \cite[Definition 6.1]{DP} if
\begin{equation}\label{eq:free}
 m_{vi}+m_{vj}\le m_{ij}+1\qquad(i,j\in N_F(v),\ i\ne j).
\end{equation}
By DiPasquale \cite[Theorem 6.2]{DP}, deleting a free vertex preserves and reflects freeness.

Abe, Nuida and Numata \cite{ANN} treated multiplicities of the form $m_{ij}=q_i+q_j+\eps_{ij}$ with $q_i\in\Z_{\ge0}$ and $\eps_{ij}\in\{0,\pm1\}$ under the hypotheses of Lemma~\ref{lem:ANN}. DiPasquale \cite[Theorem 1.1]{DP} classified the free multiplicities in the balanced cone defined below. DiPasquale, Francisco, Mermin and Schweig \cite[Theorem 1.1]{DFMS} settled the four-vertex case. As noted by M\"ucksch, R\"ohrle and Wiesner \cite[Introduction]{MRW}, the classification for the braid arrangement was still open in rank greater than three.

\begin{definition}\label{def:elim}
Let $b$ be a weight on $I$. For distinct $u,i,j\in I$ put
$\Delta_u(i,j):=b_{ui}+b_{uj}-b_{ij}$.
We call $b$ \emph{balanced} if $\Delta_u(i,j)\ge-1$ for all such triples, including those with zero weights. These inequalities define the balanced cone.

For balanced $b$ with $|I|\ge3$, delete the least $u\in I$ for which a single integer $r$ satisfies
\begin{equation}\label{eq:elig}
 |\Delta_u(i,j)-2r|\le1\qquad(i,j\ne u,\ i\ne j)
\end{equation}
for all remaining pairs. With $M_u=\max_{i,j}\Delta_u(i,j)$ and $m_u=\min_{i,j}\Delta_u(i,j)$ over these pairs, this is equivalent to
$$
 \lceil(M_u-1)/2\rceil\le\lfloor(m_u+1)/2\rfloor .
$$
Repeat this deletion on the induced weight. We say that $b$ \emph{admits balanced elimination} if $b$ is balanced and at most two vertices remain when no further deletion is possible.
\end{definition}
Here $\lceil x\rceil$ and $\lfloor x\rfloor$ denote the ceiling and the floor of $x$.

Our first result proves DiPasquale's conjecture \cite[Conjecture 6.7]{DP}.

\begin{theorem}\label{thm:structure}
Let $m$ be a positive multiplicity on $K_I$.
\begin{enumerate}[label=\textup{(\roman*)}]
\item If $m$ is free and lies outside the balanced cone, then $m$ has a free vertex.
\item The multiplicity $m$ is free if and only if a succession of deletions of free vertices reduces $m$ to a weight admitting balanced elimination. The succession may be empty.
\end{enumerate}
\end{theorem}

Theorem~\ref{thm:structure}(i) is the essential step. We use the four-vertex case to locate the possible free vertices. We then show that the failure of all these vertices to be free would give an obstruction on five or six vertices (Lemma~\ref{lem:unbalanced}).

Outside the balanced cone one may delete any free vertex. If none exists, $m$ is not free. Once the weight is balanced we apply Definition~\ref{def:elim}.

\subsection{Graphic multiarrangements}

DiPasquale \cite[Corollary 5.6]{DPS} characterized freeness by the vanishing of the positive cohomology of a complex associated with generalized splines. For a constant multiplicity $r\ge2$ he showed that freeness is equivalent to every block of $F$ being complete \cite[Theorem 6.8]{DPS}.

Our criterion uses successive contractions of the weighted graph. At each step we contract an edge incident with a prescribed simplicial vertex. For integers $d>0$ and $a,b\ge0$ put
\begin{equation}\label{eq:kappa}
 \kappa(d,a,b)=\min\left\{a+b,\ \max\left\{a,b,\left\lfloor\frac{d+a+b}{2}\right\rfloor\right\}\right\}.
\end{equation}
This is the Euler multiplicity for three lines of multiplicities $d,a,b$ upon restriction to the first line (Section~\ref{sec:two}).

\begin{definition}\label{def:rule}
Start with a weight $m^{(0)}$ on $I$. At step $t\ge1$ write $m=m^{(t-1)}$ and let $F$ be its support. If $F$ has no edge, stop. Otherwise let $v$ be the least nonisolated simplicial vertex of $F$. Put $N=N_F(v)$ and $C=N_F[v]$. Choose $x\in N$ as follows.
\begin{enumerate}[label=\textup{(\roman*)}]
\item If $m|_C$ has a free vertex, let $w$ be the least such vertex. Put $x=w$ if $w\ne v$ and $x=\min N$ if $w=v$.
\item Otherwise let $x$ be the least member of $N$ for which decreasing $m_{vx}$ by one in $m|_C$ gives a weight admitting balanced elimination.
\end{enumerate}
If $v$ or $x$ does not exist, the procedure fails. Contract $v$ to $x$ by deleting $v$ and putting
\begin{equation}\label{eq:update}
 m'_{xi}=\kappa(m_{vx},m_{vi},m_{xi})\qquad(i\in N\setminus\{x\}).
\end{equation}
Here the $m_{ij}$ on the right are the weights \emph{before} the decrease in \textup{(ii)}. All other weights and all remaining labels are unchanged. In particular we keep isolated vertices. Set $m^{(t)}=m'$ and put
\begin{equation}\label{eq:h}
 h_t=|m^{(t-1)}|-|m^{(t)}|,\qquad |m|=\sum_{i<j}m_{ij}.
\end{equation}
The sum is over the current vertex set. We say that the procedure \emph{succeeds} if it stops at a weight with no edges. In that case denote by $T$ the number of contractions.
\end{definition}

For $0\le a\le b\le c$ define $\tau(a,b,c)$ by the first equality below and extend $\tau$ symmetrically. For a weight $m$ define $\Pi(m)$ by the second equality.
\begin{equation}\label{eq:Pi}
\begin{aligned}
 \tau(a,b,c)&=ab-\left\lfloor\frac{\max\{0,a+b-c\}^2}{4}\right\rfloor,\\
 \Pi(m)&=\sum_{i<j}\binom{m_{ij}}2+\sum_{i<j<h}\tau(m_{ij},m_{jh},m_{ih}).
\end{aligned}
\end{equation}
We use $\binom d2=d(d-1)/2$ and take empty sums to be zero. Write $c(F)$ for the number of components of $F$, including isolated vertices.

\begin{theorem}\label{thm:graphic}
Let $m$ be a weight on $I$ with support $F$. Then $(\A_0(F),m)$ is free if and only if the procedure of Definition~\ref{def:rule} starting with $m$ succeeds and
\begin{equation}\label{eq:graph}
 \sum_{t=1}^{T}\binom{h_t}2=\Pi(m).
\end{equation}
In this case $T=|I|-c(F)$ and
\begin{equation}\label{eq:graphexp}
 \exp(m)=\{0^{c(F)}\}\uplus\{h_1,\ldots,h_T\}.
\end{equation}
\end{theorem}

If $m$ is free, at any nonisolated simplicial vertex we can decrease one incident multiplicity by one and preserve freeness (Lemmas~\ref{lem:prescribed} and \ref{lem:glue}). Lemma~\ref{lem:defect} gives a numerical condition for recovering freeness from a contraction. Summing these conditions gives \eqref{eq:graph}. As Example~\ref{ex:4}(1) shows, the procedure can succeed even when \eqref{eq:graph} fails.

The \emph{inductively free} multiarrangements \cite[Definition 0.9]{ATW} form the smallest class containing the empty arrangements and closed under addition when the deletion and Euler restriction (Section~\ref{sec:two}) belong to the class and the exponents of the restriction are contained, as a multiset, in those of the deletion.

\begin{corollary}\label{cor:ind}
A graphic multiarrangement is free if and only if it is inductively free.
\end{corollary}

Conrad and R\"ohrle \cite[Theorem 1.1 and Corollary 1.2]{CR} proved inductive freeness for all constant multiplicities and certain nonconstant multiplicities on the braid arrangement.

\subsection{Deformations}

For $i<j$ let $\Sigma_{ij}$ be a finite subset of $\K$, possibly empty. Write $\Sigma=(\Sigma_{ij})_{i<j}$ and put
$$
 H_{ij}(r):=\{v\in V\mid x_i(v)-x_j(v)=r\},\qquad
 \mathcal D(\Sigma):=\{H_{ij}(r)\mid 1\le i<j\le\ell,\ r\in\Sigma_{ij}\}.
$$
Thus $\mathcal D(\Sigma)$ is an affine deformation of a graphic arrangement. Let $z$ be the coordinate on the last factor of $V\oplus\K$. The \emph{cone} over $\mathcal D(\Sigma)$ is
$$
 \cA\mathcal D(\Sigma):=\{H_\infty\}\cup
 \{\ker(x_i-x_j-rz)\mid i<j,\ r\in\Sigma_{ij}\},\qquad H_\infty=\ker z .
$$
We use $S[z]$ as its coordinate ring and write $\partial_z=\partial/\partial z$.
Let $m_{ij}=|\Sigma_{ij}|$ for $i<j$ and let $m$ be the corresponding weight on $[\ell]$. For $i<j<h$ put
$$
 N_{ijh}:=\bigl|\{(r,s)\in\Sigma_{ij}\times\Sigma_{jh}\mid r+s\in\Sigma_{ih}\}\bigr|.
$$
This is the number of triples $H_{ij}(r),H_{jh}(s),H_{ih}(t)$ in $\mathcal D(\Sigma)$ with nonempty intersection.

\begin{theorem}\label{thm:main}
The cone $\cA\mathcal D(\Sigma)$ is free if and only if the procedure of Definition~\ref{def:rule} starting with $m$ succeeds and
\begin{equation}\label{eq:main}
 \sum_{t=1}^{T}\binom{h_t}2=
 \sum_{i<j}\binom{m_{ij}}2+\sum_{i<j<h} N_{ijh}.
\end{equation}
Equivalently, $m$ is free and $N_{ijh}=\tau(m_{ij},m_{jh},m_{ih})$ for every $i<j<h$. In this case $\exp(\cA\mathcal D(\Sigma))=\{1\}\uplus\exp(m)$.
\end{theorem}

Theorem~\ref{thm:graphic} decides freeness of the Ziegler restriction to $H_\infty$. The numbers $N_{ijh}$ depend on the positions of the hyperplanes. In Example~\ref{ex:4}(3) the multiplicities are the same for two deformations, but only one of their cones is free. No order on $\K$ is needed.

For integral translates one may regard $r\in\Sigma_{ij}$ as the gain on $ij$ directed from $i$ to $j$, with gain $-r$ in the reverse direction. Suyama, Torielli and Tsujie \cite[Theorems 1.15 and 1.16]{STT} compare inductive and divisional freeness along edges for two arrangements associated with a gain graph.

Liang, Wang and Zhou \cite[Theorems 1.1 and 1.2]{LWZ} characterize supersolvability of the cone and the existence of a nice partition of the affine arrangement. They prove over any field that freeness of the cone implies chordality of the support. They also point out that both the multiplicities at infinity and the affine incidences enter the problem \cite[Section 5.2]{LWZ}. In characteristic zero Theorem~\ref{thm:main} gives a necessary and sufficient condition in terms of these data. Corollary~\ref{cor:ind} concerns the multiarrangement at infinity.

In Section~\ref{sec:shi} we return to the extended Shi arrangement. For each graph we compare two subarrangements of the Shi arrangement, one containing the braid arrangement and the other containing the Linial arrangement. Their Ziegler restrictions coincide. Counting the triples in the two cases gives the criteria of \cite{Ath,WJ}. We also consider the addition and deletion of boundary hyperplanes \cite{AT,ATran,Y}.

\section{Proofs of the main results}
\subsection{Two restrictions}\label{sec:two}

The rank of a central arrangement $\A$ is the dimension of the span of its defining forms. A \emph{flat} is an intersection of hyperplanes, possibly the empty intersection $V$. For a flat $X$ and $H_0\in\A$ the localization and restriction are
$$
 \A_X=\{H\in\A\mid X\subseteq H\},\qquad
 \A^{H_0}=\{H\cap H_0\mid H\in\A\setminus\{H_0\}\}.
$$
Write $m_X=m|_{\A_X}$. We shall use two multiplicities on $\A^{H_0}$.

Results over $\mathbb C$ apply here. The field generated over $\mathbb Q$ by the finitely many coefficients embeds in $\mathbb C$. Extension to either $\mathbb C$ or $\K$ preserves the intersection data, the kernels defining logarithmic derivations and minimal graded free resolutions.

\begin{lemma}\label{lem:two}
Every multiarrangement of rank at most two is free. For three distinct lines through the origin in a plane with multiplicities $0\le a\le b\le c$ the exponents are
\begin{equation}\label{eq:pq}
 p=\min\left\{a+b,\left\lfloor\frac{a+b+c}{2}\right\rfloor\right\},
 \qquad q=a+b+c-p.
\end{equation}
\end{lemma}
See \cite[Corollary 7]{Ziegler} for freeness and \cite[Theorem 1.5]{Wak} for \eqref{eq:pq}. For $a=0$ use the other two forms as coordinates. Unused coordinates give zero exponents.

Let $H_0=\ker\alpha$ with $m(H_0)>0$. The \emph{deletion} $(\A^-,m^-)$ decreases $m(H_0)$ by one, omitting $H_0$ if necessary. For $X\in\A^{H_0}$ choose a homogeneous basis $\theta_X,\psi_X$ of the derivation module of the two-dimensional factor of $(\A_X,m_X)$ such that $\psi_X$ is divisible by $\alpha$ and $\theta_X$ is nonzero modulo $\alpha$. The \emph{Euler multiplicity} is $m^*(X)=\deg\theta_X$ \cite{ATW}.

\begin{lemma}\label{lem:euler}
Reduction modulo $\alpha$ gives the exact sequence
\begin{equation}\label{eq:rho}
 0\longrightarrow D(\A^-,m^-)(-1)\xrightarrow{\ \alpha\ }D(\A,m)
 \xrightarrow{\ \rho\ }D(\A^{H_0},m^*).
\end{equation}
If $(\A,m)$ and $(\A^-,m^-)$ are free, then $\rho$ is onto, $(\A^{H_0},m^*)$ is free and, with $h=|m|-|m^*|$,
\begin{equation}\label{eq:expEuler}
\begin{aligned}
 \exp(\A,m)&=\{h\}\uplus\exp(\A^{H_0},m^*),\\
 \exp(\A^-,m^-)&=\{h-1\}\uplus\exp(\A^{H_0},m^*).
\end{aligned}
\end{equation}
\end{lemma}
Here $M(-1)_j=M_{j-1}$. By \cite[Propositions 2.1, 2.2 and Theorems 0.4, 0.6]{ATW}, in the free case one member of a suitable deletion basis is multiplied by $\alpha$ and the others restrict to a basis. Taking sums of degrees gives \eqref{eq:expEuler}. Freeness of the deletion alone implies surjectivity \cite[Theorem 1.2]{AD}.

Consider the forms $x_u-x_v$, $x_u-x_i$, $x_v-x_i$ with multiplicities $d,a,b$, respectively, where $d>0$. On $H_0=\{x_u=x_v\}$ the last two forms coincide. If $a,b>0$, the Euler multiplicity at $X=\{x_u=x_v=x_i\}$ is given by \cite[Proposition 4.1(2), (3), (7)]{ATW} as
$$
 m^*(X)=
 \begin{cases}
 a+b & \text{if }d\ge a+b,\\
 \max\{a,b\}&\text{if }\max\{a,b\}\ge d+\min\{a,b\},\\
 \lfloor(d+a+b)/2\rfloor&\text{otherwise}.
 \end{cases}
$$
This is $\kappa(d,a,b)$ in \eqref{eq:kappa}. If just one of $a,b$ is positive, it is unchanged. If both vanish, $X$ is absent from the restriction. Thus \eqref{eq:update} gives the Euler multiplicities upon contracting $uv$.

For $m\equiv1$ the \emph{Ziegler multiplicity} $m^{H_0}(X)$ counts the $H\ne H_0$ in $\A$ with $H\cap H_0=X$. Write $d_{H_0}\A$ for the deconing obtained by setting $\alpha=1$. For an affine arrangement $\B$ put $b_2(\B)=\sum_X(|\B_X|-1)$ over its nonempty codimension two flats, with $\B_X$ the set of hyperplanes containing $X$. In dimension $s\ge2$, $b_2(\B)$ is the coefficient of $t^{s-2}$ in the characteristic polynomial of $\B$. Write $\sigma_2(\A,m)$ for the sum, over codimension two flats $X$, of the products of the two exponents of the two-dimensional factors of $(\A_X,m_X)$.

\begin{lemma}\label{lem:b2}
\leavevmode
\begin{enumerate}[label=\textup{(\roman*)}]
\item If $\A$ is free, then $(\A^{H_0},m^{H_0})$ is free and
$\exp(\A)=\{1\}\uplus\exp(\A^{H_0},m^{H_0})$.
\item We have $b_2(d_{H_0}\A)\ge\sigma_2(\A^{H_0},m^{H_0})$. If $(\A^{H_0},m^{H_0})$ is free, equality holds if and only if $\A$ is free.
\end{enumerate}
\end{lemma}
See Ziegler \cite{Ziegler} for (i) and Abe and Yoshinaga \cite[Theorem 5.1(1), (3)]{AY} for (ii). In rank at most two both sides in (ii) vanish.

For a weight $m$ on $I$ with support $F$, put $n=|I|$, $R=\K[x_i\mid i\in I]$ and $D(m)=D(\A_0(F),m)$. Identifying derivations with their coefficient vectors, we have
\begin{equation}\label{eq:spline}
 D(m)=\{(f_i)_{i\in I}\in R^I\mid (x_i-x_j)^{m_{ij}}\text{ divides } f_i-f_j\text{ for all }i<j\}.
\end{equation}
We take $D(m|_U)$ over $\K[x_i\mid i\in U]$ unless we extend scalars explicitly. An $R$-module $M$ is \emph{reflexive} if the natural map to its double dual is an isomorphism.

\begin{lemma}\label{lem:local}
The module $D(m)$ is reflexive. If $m$ is free, then $m|_U$ is free for every $U\subseteq I$ and the support of $m$ is chordal.
\end{lemma}
\begin{proof}
Since $R$ is factorial, the divisibilities in \eqref{eq:spline} can be checked at height one primes. Thus $D(m)=\bigcap_{\htp\mathfrak p=1}D(m)_{\mathfrak p}$ in the vector space over the fraction field. This proves reflexivity.

Suppose $m$ is free and $u\in U$. Localizing at $(x_i-x_u\mid i\in U)$ leaves only the conditions on $U$. In the variables $x_i-x_u$ for $i\in U\setminus\{u\}$ this amounts, up to free summands, to extending the coefficient field by the unused variables and localizing at the homogeneous maximal ideal. A minimal graded resolution remains minimal, so $m|_U$ is free. Chordality follows from \cite[Corollary 6.3]{DPS}.
\end{proof}

Put $\sigma_2(m)=\sigma_2(\A_0(F),m)$. When $m_{ij}=|\Sigma_{ij}|$, the Ziegler restriction of $\cA\mathcal D(\Sigma)$ to $H_\infty$ is $Z(\Sigma):=(\A_0(F),m)$.

\begin{lemma}\label{lem:tau}
For every weight $m$ we have
\begin{equation}\label{eq:piSig}
 \Pi(m)=\binom{|m|}2-\sigma_2(m).
\end{equation}
For a family $\Sigma$ as in Theorem~\ref{thm:main}, with $m_{ij}=|\Sigma_{ij}|$, we have
\begin{equation}\label{eq:N}
 N_{ijh}\le \tau(m_{ij},m_{jh},m_{ih})\qquad (i<j<h).
\end{equation}
The cone $\cA\mathcal D(\Sigma)$ is free if and only if $Z(\Sigma)$ is free and equality holds in \eqref{eq:N} for every triple. Moreover, if $m$ is a free weight on $n$ vertices with exponents $d_1,\ldots,d_n$, then
\begin{equation}\label{eq:Piexp}
 \Pi(m)=\sum_{\beta=1}^{n}\binom{d_\beta}{2}.
\end{equation}
\end{lemma}
\begin{proof}
In the plane with coordinates $X=x_i-x_j$, $Y=x_j-x_h$, the families $X=r$, $Y=s$, $X+Y=t$ have $N_{ijh}$ triple points. Write $a\le b\le c$ for their sizes in increasing order. A triple point contributes two to $b_2$ and accounts for three pairs, so $b_2=ab+ac+bc-N_{ijh}$. For the exponents $p,q$ in \eqref{eq:pq},
\begin{equation}\label{eq:tauexp}
 ab+ac+bc-pq=\tau(a,b,c),
\end{equation}
since $pq=c(a+b)$ for $c\ge a+b$ and $pq=\lfloor(a+b+c)^2/4\rfloor$ otherwise. Apply Lemma~\ref{lem:b2}(ii) to the cone of these lines to obtain \eqref{eq:N}.

Two disjoint edges contribute the product of their multiplicities to $\sigma_2(m)$. The remaining codimension two flats come from triples of vertices and contribute $pq$ each, with $pq=0$ if fewer than two edges occur. Subtracting from $\binom{|m|}2$ leaves $\binom{m_{ij}}2$ for each edge and \eqref{eq:tauexp} for each triple, proving \eqref{eq:piSig}. Similarly, disjoint pairs of directions give only double intersections, whence
$$
 b_2(\mathcal D(\Sigma))-\sigma_2(m)=\sum_{i<j<h}
 \{\tau(m_{ij},m_{jh},m_{ih})-N_{ijh}\}.
$$
All summands are nonnegative. Lemma~\ref{lem:b2} gives the assertion on freeness.

For free $m$, equality of the local and global mixed products of order two \cite[Corollary 4.6]{ATWpoly} gives $\sigma_2(m)=\sum_{\alpha<\beta}d_\alpha d_\beta$. Since $\sum_\beta d_\beta=|m|$, \eqref{eq:Piexp} follows from \eqref{eq:piSig}. We give a second proof, as the length computation below will be used in Lemma~\ref{lem:defect}.

Consider the exact sequence
\begin{equation}\label{eq:Q}
 0\longrightarrow D(m)\longrightarrow R^I\xrightarrow{\ \varphi\ }
 \bigoplus_{\substack{i<j\\m_{ij}>0}}R/((x_i-x_j)^{m_{ij}})\longrightarrow Q\longrightarrow0,
\end{equation}
where $\varphi$ takes the differences $f_i-f_j$ modulo the indicated powers. Write $H_M(t)=\sum_j(\dim_\K M_j)t^j$ for the Hilbert series. At a prime of height one at most one summand of the target of $\varphi$ survives, and the localized map is onto. At a prime of height two containing the forms of two disjoint edges we can prescribe the two differences independently. Thus the only primes of height two in the support of $Q$ are of the form $(x_i-x_j,x_j-x_h)$.

At such a triple let $a\le b\le c$ be the three multiplicities in increasing order. In the two variables $x_i-x_j,x_j-x_h$ the kernel of the difference map on the three vertices has exponents $0,p,q$ by Lemma~\ref{lem:two}. Hence the Hilbert series and length of the transverse cokernel are
$$
 \frac{1-t^a-t^b-t^c+t^p+t^q}{(1-t)^2},\qquad
 \binom p2+\binom q2-\binom a2-\binom b2-\binom c2=\tau(a,b,c),
$$
respectively. In a graded prime filtration of $Q$, only height two primes contribute to the coefficient of $(1-t)^2$ in $(1-t)^nH_Q(t)$. Each is generated by two independent linear forms and occurs as often as the corresponding length. If $m$ is free, \eqref{eq:Q} gives
$$
 (1-t)^nH_Q(t)=\sum_{i<j}(1-t^{m_{ij}})-n+\sum_\beta t^{d_\beta}.
$$
Equating the coefficients of $(1-t)^2$ gives \eqref{eq:Piexp}.
\end{proof}

\subsection{Balanced multiplicities}

A signed graph on $I$ is a symmetric matrix $\eps$ with zero diagonal and entries in $\{0,1,-1\}$, denoting absent, positive and negative edges, respectively. Connectivity ignores signs. A vertex is \emph{signed-simplicial} if it satisfies \eqref{eq:signed} below. A graph is \emph{signed-eliminable} if its vertices admit an order of deletion in which each is signed-simplicial when deleted.

For $U\subseteq I$ let $\nu_U$ count the triples of odd total weight in $U$. For each four-element subset $\{a,b,c,d\}\subseteq U$ put $X=m_{ab}+m_{cd}$, $Y=m_{ac}+m_{bd}$ and $Z=m_{ad}+m_{bc}$. Denote by $\DV(m|_U)$ the sum of $(X-Y)^2+(Y-Z)^2+(Z-X)^2$ over these subsets. Part (i) below is \cite[Theorem 6.2]{DP}. Parts (ii) and (iii) follow from \cite[Theorem 1.1]{DP}. For $|U|<4$ the left hand side of \eqref{eq:DV} vanishes. Part (iv) is the contrapositive of \cite[Proposition 5.9]{DFMS}.

\begin{lemma}\label{lem:DP}
\leavevmode
\begin{enumerate}[label=\textup{(\roman*)}]
\item If $v$ is a free vertex of $m$, then $m$ is free if and only if $m|_{I\setminus\{v\}}$ is free.
\item Let $m$ be a positive multiplicity on $K_I$ in the balanced cone, i.e.,
\begin{equation}\label{eq:bal}
 m_{ij}\le m_{iu}+m_{uj}+1 \qquad (i,j,u\text{ distinct}).
\end{equation}
Then $m$ is free if and only if it can be written in the form
\begin{equation}\label{eq:ann}
 m_{ij}=q_i+q_j+\eps_{ij},\qquad q_i\in\Z_{\ge0},\quad\eps_{ij}\in\{-1,0,1\},
\end{equation}
with $\eps$ signed-eliminable.
\item If the multiplicity in \textup{(ii)} is free, then for every $U\subseteq I$,
\begin{equation}\label{eq:DV}
 \DV(m|_U)\le (|U|-1)\nu_U .
\end{equation}
\item A free positive multiplicity on $K_4$ outside the balanced cone has a free vertex.
\end{enumerate}
\end{lemma}

We use the corrected Theorem~0.3 of Abe, Nuida and Numata \cite[Appendix A]{ANN} and the remark following its proof concerning zero multiplicities. Our order of deletion is the reverse of their order of insertion.

\begin{lemma}\label{lem:ANN}
Let $b$ be a weight on $n\ge2$ vertices with $b_{ij}=2a+q_i+q_j+\eps_{ij}$ for $i\ne j$, where $a,q_i\in\Z_{\ge0}$ and $\eps$ is a signed graph. If $a=0$, assume in addition that, for every ordered pair $(i,j)$ with $\eps_{ij}=-1$ and every $s\ne i,j$,
\begin{equation}\label{eq:anncond}
 \eps_{si}<\eps_{sj}\ \Longrightarrow\ q_i>0.
\end{equation}
Then $b$ is free if and only if $\eps$ is signed-eliminable. For a signed elimination order $u_1,\ldots,u_n$, the exponents are $0$ and
$$
 an+\sum_{i}q_i+\sum_{j>t}\eps_{u_tu_j}\qquad(1\le t\le n-1).
$$
\end{lemma}

\begin{lemma}\label{lem:Nuida}
A vertex $u$ is signed-simplicial if and only if
\begin{equation}\label{eq:signed}
 |\eps_{ui}+\eps_{uj}-\eps_{ij}|\le1\qquad (i,j\ne u,\ i\ne j).
\end{equation}
Suppose that $\eps$ is signed-eliminable. Then the following assertions hold.
\begin{enumerate}[label=\textup{(\roman*)}]
\item Every induced signed subgraph is signed-eliminable.
\item Let $a,b,c,d$ be distinct and $\eps_{ab}=-\eps_{bc}=\eps_{cd}=\sigma$, where $\sigma=\pm1$. Then $\eps_{ad}=\sigma$ and either $\eps_{ac}=\sigma$ or $\eps_{bd}=\sigma$.
\item If the graph is connected and both signs occur, it has a signed-simplicial vertex incident with edges of both signs.
\end{enumerate}
\end{lemma}
In \eqref{eq:signed} two equal nonzero signs force the same sign on the opposite edge, and $\sigma,0$ exclude $-\sigma$ there. These are Nuida's conditions \cite[Lemma 3.6 and Definition 3.8]{Nuida}. For (i) restrict a deletion order as in \cite[Remark 3.4]{Nuida}. For (ii) and (iii) see \cite[Lemmas 4.6 and 5.5]{Nuida}.

\begin{lemma}\label{lem:arith}
Let $b$ be a nonnegative integral weight.
\begin{enumerate}[label=\textup{(\roman*)}]
\item If $b$ admits balanced elimination, then $b$ is free.
\item If $b$ is balanced and $b_{ij}=q_i+q_j+\eps_{ij}$ with $q_i\in\Z$ and $\eps$ signed-eliminable, then $b$ admits balanced elimination.
\end{enumerate}
In particular a balanced positive multiplicity on a complete graph is free if and only if it admits balanced elimination.
\end{lemma}
\begin{proof}
For at most two vertices both assertions are immediate. Suppose $b_{ij}=q_i+q_j+\eps_{ij}=q'_i+q'_j+\eps'_{ij}$ with integral parameters. Choose $L$ such that $q_i+L,q'_i+L\ge1$ for every $i$. Apply Lemma~\ref{lem:ANN} with $a=1$ to the two expressions for $b_{ij}+2L$, using the parameters $q_i+L-1$ and $q'_i+L-1$. Thus $\eps$ is signed-eliminable if and only if $\eps'$ is.

(i) We first obtain an expression as in (ii) by induction on $|I|$. The assertion is clear for $|I|\le2$. Let $u$ be the first vertex deleted and let $r$ be as in \eqref{eq:elig}. Put
$$
 q_u=r,\quad q_i=b_{ui}-r,\quad\eps_{ui}=0,\quad
 \eps_{ij}=b_{ij}-b_{ui}-b_{uj}+2r\quad(i,j\ne u,\ i\ne j).
$$
By \eqref{eq:elig} the entries $\eps_{ij}$ are signs or zero. By induction and the preceding observation the restriction of $\eps$ to $I\setminus\{u\}$ is signed-eliminable. Since $\eps_{ui}=0$ for every $i$, we can delete $u$ first.

If $q_i<0$, then for distinct $i,j,h$ we have
$$
 b_{ij}+b_{ih}-b_{jh}=2q_i+\eps_{ij}+\eps_{ih}-\eps_{jh}\le1.
$$
For two neighbors $j,h$ of $i$ in the support of $b$ this gives $b_{jh}\ge b_{ij}+b_{ih}-1\ge1$. Thus $i$ is a free vertex. By Lemma~\ref{lem:DP}(i) we may delete all vertices with negative parameters. For $q_i=0$ and $\eps_{ij}=-1$, we have
$$
 -1+\eps_{is}-\eps_{js}=b_{ij}+b_{is}-b_{js}\ge-1,
$$
by balance. This proves \eqref{eq:anncond} by contraposition. If at most one vertex remains, freeness is immediate. Otherwise the surviving signed graph is signed-eliminable by Lemma~\ref{lem:Nuida}(i). Lemma~\ref{lem:ANN}, including the zero-multiplicity case, gives freeness of the remaining weight. Restoring the deleted free vertices proves (i).

(ii) In a signed elimination order we have
$$
 \Delta_u(i,j)=2q_u+\eps_{ui}+\eps_{uj}-\eps_{ij}.
$$
Hence $r=q_u$ satisfies \eqref{eq:elig}. Such an order restricts to one on every induced subgraph. We may therefore delete the least eligible vertex at each stage. The last assertion follows from Lemma~\ref{lem:DP}(ii).
\end{proof}

\subsection{Free vertices and DiPasquale's conjecture}

We prove the following extension of Lemma~\ref{lem:DP}(iv). The four-vertex result will first be used to locate the possible free vertices. Two further obstructions, on five and on six vertices, suffice to complete the proof.

\begin{lemma}\label{lem:unbalanced}
Let $m$ be a free positive multiplicity on $K_I$. If $m$ is not balanced, then $m$ has a free vertex.
\end{lemma}
\begin{proof}
The assertion is vacuous for $|I|\le2$. If $|I|=3$ and $m_{ij}>m_{io}+m_{oj}+1$, then $o$ is free. Suppose $|I|\ge4$.
Put $w_{xy}:=m_{xy}-1$ for $x\ne y$. Thus $w_{xy}\ge0$, and $o$ is a free vertex if and only if
$$
 w_{xy}\ge w_{xo}+w_{oy}\qquad(x,y\ne o,\ x\ne y).
$$
Since \eqref{eq:bal} fails, we may fix $i,j$ such that $w_{ij}\ge w_{iu}+w_{uj}+3$ for some $u$. Let $Q$ be the set of vertices $o\ne i,j$ at which $w_{io}+w_{jo}$ is minimum. Put $P_0:=I\setminus(Q\cup\{i,j\})$. Fix $o\in Q$ and write
\begin{equation}\label{eq:g}
 w_{io}=A,\qquad w_{jo}=B,\qquad w_{ij}=A+B+g,\quad g\ge3.
\end{equation}

For $x\ne i,j,o$ the restriction to $\{i,j,o,x\}$ is free by Lemma~\ref{lem:local} and is not balanced. By Lemma~\ref{lem:DP}(iv) it has a free vertex. Neither $i$ nor $j$ is free by \eqref{eq:g}. If $x$ is free, then
$$
 A\ge w_{ix}+w_{xo},\qquad B\ge w_{jx}+w_{xo}.
$$
By the choice of $o$ we have $w_{ix}+w_{jx}\ge A+B$. Hence $x\in Q$, $w_{xo}=0$ and $(w_{ix},w_{jx})=(A,B)$. If $x\in Q$ and $o$ is free, the inequalities $w_{ix}\ge A+w_{ox}$ and $w_{jx}\ge B+w_{ox}$ give the same equalities. Consequently
\begin{equation}\label{eq:Qrow}
 w_{oo'}=0\quad(o\ne o'\in Q),\qquad
 (w_{io},w_{jo})=(A,B)\quad(o\in Q).
\end{equation}
For $p\in P_0$ only $o$ can be free in $\{i,j,o,p\}$. Thus
\begin{equation}\label{eq:anchors}
 w_{ip}\ge A+w_{op},\qquad w_{jp}\ge B+w_{op}\qquad(o\in Q).
\end{equation}

We shall prove the following two assertions.
\begin{enumerate}[label=\textup{(\roman*)}]
\item We have
\begin{equation}\label{eq:outer}
 w_{pq}\ge w_{po}+w_{oq}\qquad(o\in Q,\ p,q\in P_0,\ p\ne q).
\end{equation}
\item The vectors $(w_{op})_{p\in P_0}$, $o\in Q$, are totally ordered by the componentwise order.
\end{enumerate}
Choose $o\in Q$ with least vector in (ii). By \eqref{eq:g}--\eqref{eq:anchors}, $o$ satisfies the required inequalities for pairs meeting $\{i,j\}$. All weights $w$ within $Q$ vanish. For $o'\in Q\setminus\{o\}$ and $p\in P_0$ we have $w_{o'p}\ge w_{op}=w_{o'o}+w_{op}$. Assertion (i) takes care of the remaining pairs. Thus (i) and (ii) imply the lemma.

\partproof{A construction}
Fix a subset $U\subseteq I$. The positive weight $m|_U$ is free by Lemma~\ref{lem:local}. Use coordinates $X_x$ for $x\in U$. Choose $r_x\in\Z_{\ge0}$ and, for each unordered pair, write
$$
 \delta_{xy}:=w_{xy}-r_x-r_y=a_{xy}+a_{yx},\qquad a_{xy},a_{yx}\in\Z.
$$
For each ordered pair of distinct vertices $x,y$ put
\begin{equation}\label{eq:interval}
 I_{xy}=[-r_x-a_{xy},\,r_y+a_{yx}],\qquad
 \theta_{xy}=\frac{a_{yx}-a_{xy}}{2}.
\end{equation}
Then $|I_{xy}|=r_x+r_y+a_{xy}+a_{yx}+1=m_{xy}$ and $I_{yx}=-I_{xy}$. Take the hyperplanes $X_x-X_y=s$ for $s\in I_{xy}$, using one orientation for each pair. We claim that their cone is free if, for all distinct $x,y,z$,
\begin{equation}\label{eq:center}
 |\theta_{xy}+\theta_{yz}+\theta_{zx}|\le\tfrac12 .
\end{equation}

Indeed the midpoint of $I_{xy}$ is $(r_y-r_x)/2+\theta_{xy}$. In counting the solutions of $s_{xy}+s_{yz}+s_{zx}=0$ with $s_{ab}\in I_{ab}$ we may take the two shorter intervals as summands and the negative of the longest as target. Write their sizes as $a\le b\le c$. By \eqref{eq:center} the midpoints of the sum interval and the target differ by at most $1/2$. The multiplicities of the successive elements of the sum interval are
$$
 1,2,\ldots,a-1,\ \underbrace{a,\ldots,a}_{b-a+1},\ a-1,\ldots,2,1.
$$
The two end strings are empty when $a=1$. The sum interval has length $a+b-1$, counting lattice points. If $c\ge a+b-1$, the target contains it, since the endpoints are integral. Otherwise the target lies inside the sum interval. If it omits $s$ entries at one end and $t$ at the other, then
$$
 s+t=a+b-1-c\le a-1,\qquad |s-t|\le1.
$$
In particular no entry of the constant part is omitted. The number of omitted representations is
$$
 \frac{s(s+1)}2+\frac{t(t+1)}2=\left\lfloor\frac{(a+b-c)^2}{4}\right\rfloor.
$$
Indeed, after interchanging $s,t$ if necessary we have $s=\lfloor(a+b-1-c)/2\rfloor$ and $t=\lceil(a+b-1-c)/2\rceil$. Thus in both cases there are precisely $\tau(a,b,c)$ solutions. Since the restriction at infinity is $m|_U$, Lemma~\ref{lem:tau} proves the claim. Here the intervals are auxiliary. They are chosen after $m|_U$ is known to be free.

For an integral vector $t=(t_x)$ let $F(t)$ be the graph whose edges are the pairs $xy$ with $t_x-t_y\in I_{xy}$. Equivalently $xy$ is an edge if and only if
\begin{equation}\label{eq:gap}
 G_{xy}\le a_{xy},\quad G_{yx}\le a_{yx},\qquad G_{xy}=t_y-t_x-r_x .
\end{equation}
Let $X$ be the intersection of the hyperplanes of this cone containing $(t,1)$. Its localization consists of those hyperplanes, one for each edge of $F(t)$. In particular $H_\infty$ is absent. The coordinates $Y_x=X_x-t_xz$ identify the localization with the graphic arrangement of $F(t)$ with one unused coordinate. Localizations of a free arrangement are free \cite[Theorem 4.37]{OT}. Thus \eqref{eq:center} implies that $F(t)$ is chordal by Lemma~\ref{lem:local}.

\partproof{Proof of \textup{(i)}}
Suppose that \eqref{eq:outer} fails. On the five vertices $i,j,o,p,q$ write
$$
 w_{op}=u,\qquad w_{oq}=v,\qquad w_{pq}=u+v-h,\qquad h\ge1.
$$
Put $(r_i,r_j,r_o,r_p,r_q)=(A,B,0,u,v)$ and $(b_x,c_x)=(\delta_{xp},\delta_{xq})$ for $x=i,j$. By \eqref{eq:anchors}, $b_x,c_x\ge0$. Apart from these four entries the only nonzero $\delta$'s are $\delta_{ij}=g$ and $\delta_{pq}=-h$.

Fix $x=i$ or $j$ and put $(b,c)=(b_x,c_x)$. Suppose that $u+b>0$ and $v+c>0$. No vertex of $\{x,o,p,q\}$ is free. Indeed, $o$ fails the inequality on $p,q$. For $x$ to be free one would need $u+v-h\ge2r_x+u+v+b+c$. For $p$ or $q$ to be free one would need $2u+b\le0$ or $2v+c\le0$, respectively. The restriction is therefore balanced by Lemma~\ref{lem:DP}(iv).

Replacing $m_{xy}$ by $\delta_{xy}$ subtracts the same number from each of the three opposite-edge sums. The new sums are $-h,b,c$. On a triangle, the sum of the $m$'s is odd precisely when the sum of the $\delta$'s is even. Hence \eqref{eq:DV} gives
\begin{equation}\label{eq:bound5}
 (h+b)^2+(h+c)^2+(b-c)^2\le 3\nu,
\end{equation}
where $\nu$ is the number of even entries in $b,c,-h,b+c-h$, counted with multiplicity. If the largest of three integers exceeds the smallest by at least three, the sum of their squared pairwise differences is at least $9+4+1=14$. Since $3\nu\le12$, we have $h+\max\{b,c\}\le2$. Up to interchanging $b,c$ the calculation is as follows.
$$
\begin{array}{ccccc}
\toprule
 h &(b,c)&\text{left side of \eqref{eq:bound5}}&\nu&\text{admissible}\\
\midrule
 1&(0,0)&2&2&\text{yes}\\
 1&(1,0)&6&2&\text{yes}\\
 1&(1,1)&8&0&\text{no}\\
 2&(0,0)&8&4&\text{yes}\\
\bottomrule
\end{array}
$$
Thus if $u+b>0$ and $v+c>0$,
\begin{equation}\label{eq:rows5}
 (h,b,c)\in\{(2,0,0),(1,0,0),(1,1,0),(1,0,1)\}.
\end{equation}

\partproof{Case 1. $u,v>0$}
Both pairs $(b_x,c_x)$ satisfy \eqref{eq:rows5}. Throughout the proof of (i) we split each zero $\delta$ as $0+0$. If $h=1$, set
$$
 a_{pq}=-1,\quad a_{qp}=0,\quad
 a_{xp}=b_x,\quad a_{px}=0,\quad a_{qx}=c_x,\quad a_{xq}=0\qquad(x=i,j).
$$
If $g$ is even let $a_{ij}=a_{ji}=g/2$. If $g$ is odd put
$$
 a_{ij}=(g-\sigma)/2,\qquad a_{ji}=(g+\sigma)/2,
$$
where $\sigma\in\{1,-1\}$ is the first nonzero member of $b_j-b_i,c_i-c_j,1$, in this order. If the first two members are nonzero, they have the same sign by \eqref{eq:rows5}. The cyclic sums in \eqref{eq:center} for $ijp,ijq,xpq$ are, respectively,
$$
 \theta_{ij}-\frac{b_j-b_i}{2},\qquad
 \theta_{ij}-\frac{c_i-c_j}{2},\qquad \frac{1-b_x-c_x}{2}.
$$
Their absolute values are at most $1/2$. On a triangle through $o$ at most one of the three terms is nonzero and its absolute value is at most $1/2$.

If $h=2$, then $b_x=c_x=0$ for $x=i,j$. Put $a_{pq}=a_{qp}=-1$, $a_{ij}=\lfloor g/2\rfloor$ and $a_{ji}=\lceil g/2\rceil$. Only the pair $ij$ can give a nonzero $\theta$, so \eqref{eq:center} holds also in this case.

Since $g\ge3$ we may write $\{i,j\}=\{L,R\}$ with $a_{LR}\ge2$. Put
$$
 t_L=-r_L-1,\qquad t_p=-u,\qquad t_o=t_q=0,\qquad t_R=1 .
$$
The following five pairs satisfy \eqref{eq:gap}.
$$
\begin{array}{ccc}
\toprule
 xy&(G_{xy},G_{yx})&\text{sufficient bounds}\\
\midrule
 Lp&(1-u,-r_L-1)& u\ge1,\quad a_{Lp},a_{pL}\ge0\\
 po&(0,-u)&a_{po}=a_{op}=0\\
 oq&(0,-v)&a_{oq}=a_{qo}=0\\
 qR&(1-v,-r_R-1)&v\ge1,\quad a_{qR},a_{Rq}\ge0\\
 LR&(2,-r_L-r_R-2)&a_{LR}\ge2,\quad a_{RL}\ge0\\
\bottomrule
\end{array}
$$
For the other pairs we have
$$
 G_{Lo}=G_{oR}=G_{Lq}=G_{pR}=1>0=a_{Lo}=a_{oR}=a_{Lq}=a_{pR},
 \qquad G_{pq}=0>a_{pq}=-1.
$$
Consequently $F(t)$ is the five-cycle $L,p,o,q,R,L$, a contradiction.

\partproof{Case 2. $\min\{u,v\}=0$}
By symmetry let $u=0$. Then $v\ge h\ge1$. Since $p\notin Q$, at least one of $b_i,b_j$ is positive. We may assume $b_i>0$. By \eqref{eq:rows5}, $h=1$ and $(b_i,c_i)=(1,0)$. If $b_j>0$, the same argument gives $(b_j,c_j)=(1,0)$. Otherwise $(b_j,c_j)=(0,T_0)$ with $T_0\ge0$. Put
$$
 a_{pq}=-1,\quad a_{qp}=0,\quad a_{ip}=1,\quad a_{pi}=0,\quad
 a_{ij}=\lceil g/2\rceil,\quad a_{ji}=\lfloor g/2\rfloor.
$$
For $(b_j,c_j)=(1,0)$ set $a_{jp}=1$, $a_{pj}=0$. For $(b_j,c_j)=(0,T_0)$ set $a_{qj}=\lceil T_0/2\rceil$, $a_{jq}=\lfloor T_0/2\rfloor$. Let $\gamma,\zeta$ be the remainders of $g,T_0$ modulo two, respectively, using $\zeta$ only in the second case. The cyclic sums for the triangles not containing $o$ are
$$
\begin{array}{ccc}
\toprule
 \text{triangle}& (b_j,c_j)=(1,0)&(b_j,c_j)=(0,T_0)\\
\midrule
 ijp&-\gamma/2&(1-\gamma)/2\\
 ijq&-\gamma/2&(\zeta-\gamma)/2\\
 ipq&0&0\\
 jpq&0&(1-\zeta)/2\\
\bottomrule
\end{array}
$$
For triangles through $o$ there is at most one nonzero term, of absolute value $1/2$. Thus \eqref{eq:center} holds. Take the same $t$ as in Case~1 with $L=i$, $R=j$ and $t_p=0$. Now $G_{ip}=1=a_{ip}$. The four other edges and the five nonedges satisfy the inequalities of Case~1. We obtain the same contradiction. This proves (i).

We have proved the lemma for $|I|\le5$. Indeed $|Q|+|P_0|=|I|-2\le3$. Thus $|Q|=1$ or $|P_0|\le1$, and (ii) is automatic. In proving (ii) we shall apply this conclusion only to a set of five vertices.

\partproof{Proof of \textup{(ii)}}
Suppose that two vectors are incomparable. There exist $o,o'\in Q$ and $p,q\in P_0$ such that
$$
 w_{op}=u,\quad w_{o'p}=u+d,\quad w_{o'q}=v,\quad w_{oq}=v+e,\qquad d,e\ge1 .
$$
On $\{o,o',p,q\}$ neither $o$ nor $o'$ is free, as is seen on the pairs $(o',q)$ and $(o,p)$, respectively. The pair $(o,o')$ excludes both $p$ and $q$. Hence the restriction is balanced. Put $s_0=w_{pq}-u-v$. Subtracting $u+v+2$ from each of the three opposite-edge sums gives $s_0,0,d+e$. By Lemma~\ref{lem:DP}(iii) the sum of the squared differences is at most $3\cdot4$. As in (i), their range is at most two. Thus $d=e=1$ and $0\le s_0\le2$.

Put $(r_i,r_j,r_o,r_{o'},r_p,r_q)=(A,B,0,0,u,v)$. The four triangle sums of the $\delta$'s on $\{o,o',p,q\}$ are $1,1,s_0+1,s_0+1$. If $s_0$ were even, the right hand side of \eqref{eq:DV} would vanish and the left hand side would be positive. Thus $s_0=1$. By \eqref{eq:anchors} the nonzero $\delta$'s are
$$
 \delta_{ij}=g,\qquad \delta_{o'p}=\delta_{oq}=\delta_{pq}=1,\qquad
 \delta_{xp}=1+b_x,\quad\delta_{xq}=1+c_x\quad(x=i,j),
$$
where $b_x,c_x\ge0$.

On $\{x,o,o',p,q\}$, $x=i,j$, the vertex $x$ fails the inequality on $o,p$ and the other four vertices are already excluded. By the five-vertex case just proved, this restriction is balanced. Apply \eqref{eq:bal} to $xp$ with center $o$ and to $xq$ with center $o'$. We obtain $b_x,c_x\le1$.

If $b_x=c_x=1$, the three opposite-edge sums of the $\delta$'s on deleting $x,o,o',p,q$, respectively, are, in increasing order,
$$
 (0,1,2),\quad(1,2,3),\quad(1,2,3),\quad(0,1,2),\quad(0,1,2).
$$
Each triple contributes six to $\DV$. The triangles with even sum of the $\delta$'s are exactly $xoo',xop,xo'q,opq,o'pq$. This contradicts \eqref{eq:DV}, since $30>4\cdot5$. We are left with the following possibilities for $(b_x,c_x)$, listed in this order.
\begin{equation}\label{eq:rows6}
 (1,0),\qquad (0,0),\qquad (0,1).
\end{equation}

Give $a_{xy}$ and $a_{yx}$ the common value $\lfloor\delta_{xy}/2\rfloor$. For odd $\delta_{xy}$ write $x\to y$ if one is to be added to $a_{xy}$. Choose
$$
 p\to o',\qquad o\to q,\qquad p\to q.
$$
For $x=i,j$ choose $p\to x$ if $b_x=0$ and $x\to q$ if $c_x=0$. If $g$ is odd, direct $ij$ from the earlier pair in \eqref{eq:rows6} to the later pair. Either direction will do for equal pairs.

We verify \eqref{eq:center}. A single arrow contributes $\pm1/2$. Two arrows with a common head or tail cancel in the cyclic sum. Three arrows forming a transitive triangle give $\pm1/2$. On $\{o,o',p,q\}$ any two arrows in a triangle have a common head or tail. The same holds for a triangle containing just one of $i,j$ and at least one of $o,o'$. On $x,p,q$ the three cases of \eqref{eq:rows6} give, respectively, two arrows into $q$, a transitive triangle and two arrows out of $p$. On $i,j,o$ and $i,j,o'$ only $ij$ can have an arrow. For $i,j,p$ there is just one arrow out of $p$ when precisely one of $b_i,b_j$ is zero. It points to the later pair in \eqref{eq:rows6}, hence has a common head with the arrow on $ij$ if present. Similarly, a single arrow into $q$ on $i,j,q$ starts at the earlier pair. If both arrows from $p$ or both arrows into $q$ occur, they have a common tail or head, and adding either orientation on $ij$ gives a transitive triangle. This proves \eqref{eq:center}.

Choose $\{L,R\}=\{i,j\}$ with $a_{LR}\ge2$ and put
$$
 t_L=-r_L-1,\quad t_p=-u-1,\quad t_{o'}=t_o=0,\quad t_q=t_R=1.
$$
For $Lp$ and $qR$ the pairs $(G_{xy},G_{yx})$ are $(-u,-r_L)$ and $(-v,-r_R)$, respectively. For $po'$ and $oq$ the forward values are one and the reverse values are negative. Both values for $o'o$ are zero. Finally $G_{LR}=2$ and $G_{RL}<0$. Thus these six pairs satisfy \eqref{eq:gap}. The other nine pairs do not, since
$$
\begin{array}{ccc}
\toprule
 \text{ordered pairs }xy&G_{xy}&a_{xy}\\
\midrule
 Lo,\ Lo',\ po,\ o'q,\ o'R,\ oR&1&0\\
 Lq,\ pR&2&\le1\\
 pq&2&1\\
\bottomrule
\end{array}
$$
It follows that $F(t)$ is the six-cycle $L,p,o',o,q,R,L$, a contradiction. This proves (ii) and the lemma.
\end{proof}

\begin{proof}[Proof of Theorem~\ref{thm:structure}]
Part (i) is Lemma~\ref{lem:unbalanced}. Starting with a free multiplicity, apply (i) while the multiplicity is not balanced. Each deletion gives a free positive multiplicity on a smaller complete graph by Lemma~\ref{lem:DP}(i). The process reaches a balanced multiplicity, which admits balanced elimination by Lemma~\ref{lem:arith}. Conversely a weight admitting balanced elimination is free. Apply Lemma~\ref{lem:DP}(i) to the deleted vertices in reverse order.
\end{proof}

\begin{remark}
By Lemma~\ref{lem:DP}(ii), a balanced terminal multiplicity is free precisely when it admits an expression \eqref{eq:ann} with $\eps$ signed-eliminable. Thus the description in Theorem~\ref{thm:structure} is equivalent to that in \cite[Corollary 6.6 and Conjecture 6.7]{DP}.
\end{remark}

\subsection{Decreasing a multiplicity at a prescribed vertex}

In a complete graph there may be no free vertex, even when the multiplicity is free. We shall need the following assertion for the clique $N_F[v]$. In this assertion $v$ is fixed before the edge is chosen.

\begin{lemma}\label{lem:prescribed}
Let $m$ be a free positive multiplicity on $K_C$, where $|C|\ge2$. Fix $v\in C$. Then there exists $x\in C\setminus\{v\}$ as in \textup{(i)} or \textup{(ii)} of Definition~\ref{def:rule}, with $N=C\setminus\{v\}$. For any such choice, decreasing $m_{vx}$ by one gives a free weight.
\end{lemma}
\begin{proof}
If $C$ has a free vertex, let $w$ be the least one. The edge chosen in (i) is incident with $w$. After the decrease the remaining neighbors of $w$ still form a clique and the inequalities at $w$ are preserved. This includes the case $m_{vx}=1$, when the edge disappears. The induced weight on $C\setminus\{w\}$ is unchanged. Apply Lemma~\ref{lem:DP}(i). In particular the assertion holds for $|C|=2$.

Suppose that $C$ has no free vertex. By Lemmas~\ref{lem:unbalanced} and \ref{lem:DP}(ii), $m$ is balanced and admits an expression \eqref{eq:ann} with $\eps$ signed-eliminable. By Lemma~\ref{lem:arith}(i) it suffices to find one $x$ as in Definition~\ref{def:rule}\textup{(ii)}.

For distinct $i,j\ne v$ set $T_v(i,j):=\eps_{vi}+\eps_{vj}-\eps_{ij}$. Let $P,M,O$ consist of the vertices $i\ne v$ for which $\eps_{vi}$ is $1,-1,0$, respectively.
We use $P,M,O$ for the current signed graph at $v$. An inequality for $T_v$ without arguments is to hold for all such pairs.

\claim{1} For each $v$ we have
\begin{equation}\label{eq:one}
 \min_{i,j}T_v(i,j)\ge-1\qquad\text{or}\qquad \max_{i,j}T_v(i,j)\le1 .
\end{equation}

\subproof The inequality $T_v(i,j)>1$ occurs in just two cases.
\begin{enumerate}[label=(H\arabic*),leftmargin=3.3em]
\item $p_1,p_2\in P$ with $\eps_{p_1p_2}\le0$,
\item $p\in P$, $o\in O$ with $\eps_{po}=-1$.
\end{enumerate}
Denote the two cases obtained by reversing signs by (L1) and (L2). They correspond to $T_v(i,j)<-1$.

In (H1), $\eps_{np_1},\eps_{np_2}\le0$ for any $n\in M$. Indeed if $\eps_{np_2}=1$, apply Lemma~\ref{lem:Nuida}(ii) to $p_1,v,n,p_2$ to get $\eps_{p_1p_2}=1$. In (H2) apply the same lemma to $o,p,v,n$. We obtain $\eps_{on}=-1$ and, since $\eps_{ov}=0$, also $\eps_{pn}=-1$.

It follows that (H2) excludes (L1). For $n_1,n_2\in M$ the path $n_1,p,v,n_2$ would give $\eps_{n_1n_2}=-1$. Also (H2) excludes (L2), since (L2) gives $\eps_{pn}=1$ by sign reversal. Similarly (H1) excludes (L2). If (H1) and (L1) both hold, all entries between $\{p_1,p_2\}$ and $\{n_1,n_2\}$ are zero. In the subgraph on these four vertices and $v$ no vertex is signed-simplicial. In fact $v$ fails \eqref{eq:signed}, $T_{p_i}(v,n_1)=2$ and $T_{n_i}(v,p_1)=-2$. This contradicts Lemma~\ref{lem:Nuida}(i) and proves Claim~1.

\claim{2} We may choose the expression \eqref{eq:ann} so that
\begin{equation}\label{eq:norm}
 M=\varnothing,\qquad P\ne\varnothing,\qquad q_i\ge0\quad(i\in C).
\end{equation}

\subproof Suppose first that $T_v(i,j)\ge-1$ for all $i,j$. Denote the set of positive neighbors of $d$ by $P(d)$ and put
$$
 D=M,\qquad U=\{v\}\cup\bigcup_{d\in D}P(d).
$$
For $d_1,d_2\in D$, $d_1\ne d_2$, we have $-2-\eps_{d_1d_2}\ge-1$. Thus $D$ is a negative clique. If $p\in P(d)$ with $d\in D$, the inequality at $(d,p)$ gives $\eps_{vp}=1$. For $p'\in P\setminus\{p\}$ apply Lemma~\ref{lem:Nuida}(ii) to $p,d,v,p'$ to obtain $\eps_{pp'}=1$. Thus $U$ is a positive clique. If $p$ has a negative neighbor $z\notin D$, the path $z,p,d,v$ gives $\eps_{zv}=-1$, a contradiction. Hence every negative neighbor of a member of $U$ belongs to $D$, and every positive neighbor of a member of $D$ belongs to $U$.

Put $s_i=1$ on $U$, $s_i=-1$ on $D$ and $s_i=0$ elsewhere. Set
$$
 q_i'=q_i+s_i,\qquad \eps'_{ij}=\eps_{ij}-s_i-s_j .
$$
The weight is unchanged. The signs within $U$ and within $D$ are reversed, and those between $U$ and $D$ are unchanged. For $j\notin U\cup D$, $\eps_{ij}\in\{0,1\}$ if $i\in U$ and $\eps_{ij}\in\{-1,0\}$ if $i\in D$. Hence the new entries belong to $\{0,\pm1\}$, and the new row at $v$ is nonpositive. This is the first change. If $T_v\le1$, form $U,D$ using $-\eps$ and take the negatives of the corresponding $s_i$ in the displayed formula. This second change makes the row at $v$ nonnegative. Each change preserves signed eliminability by the observation at the beginning of the proof of Lemma~\ref{lem:arith}.

We can first make all the $q_i$ positive. If $q_z=0$, then $T_z\ge-1$ by balance. Apply the first change at $z$. For a negative neighbor $d$ we have $m_{zd}=q_d-1>0$, so $q_d\ge2$. Thus $q_z$ increases and no positive parameter becomes zero. The number of zero parameters strictly decreases.

Apply Claim~1 to the resulting expression at the prescribed vertex $v$. If $T_v\le1$, use the second change. Otherwise $T_v\ge-1$. Use the first change, then decrease the new $q_v$ by one and increase each new $\eps_{vi}$, $i\ne v$, by one. In the latter case the first change has increased $q_v$ by one and made its row nonpositive. In either case all parameters remain nonnegative and the row at $v$ is nonnegative. If the row is zero then $q_v>0$, since $q_v=0$ would give
$$
 m_{vi}+m_{vj}-m_{ij}=-\eps_{ij}\le1,
$$
contrary to the assumption that $C$ has no free vertex. For a zero row decrease $q_v$ by one and set $\eps_{vi}=1$ for all $i\ne v$. Once more the weight is unchanged and the observation in Lemma~\ref{lem:arith} applies. This proves Claim~2.

For $a\ne b$ write $a\preceq b$ if $\eps_{ai}\le\eps_{bi}$ for every $i\notin\{a,b\}$. Put $a\preceq a$. This is a preorder. Indeed, if $a\preceq b\preceq c$ with $a,b,c$ distinct, the only inequality to be checked is $\eps_{ab}\le\eps_{cb}$, which follows from $\eps_{ab}\le\eps_{ac}\le\eps_{bc}$. Write $a\sim b$ if both $a\preceq b$ and $b\preceq a$, and $a\prec b$ if $a\preceq b$ and $a\not\sim b$. Interchanging two equivalent vertices preserves $\eps$.

\claim{3} Suppose $\eps$ is signed-eliminable and the row at $v$ is nonnegative. There exist a signed elimination order $\pi$ ending in $v$ and a linear order $\sigma$ on $P$ extending $\prec$ with the following property. If $t,j\in P$ and $t$ precedes $j$ in $\pi$, then
\begin{equation}\label{eq:order}
 \eps_{tj}=1\ \Longrightarrow\ t<_\sigma j,\qquad
 \eps_{tj}=-1\ \Longrightarrow\ j<_\sigma t .
\end{equation}
The relative order in $\sigma$ of the members of $P$ in each equivalence class may be prescribed.

\subproof We argue by induction on the number of vertices. For at most two vertices the assertion is clear. Choose a signed-simplicial vertex $t\ne v$. If the graph is disconnected, take such a vertex in a component not containing $v$. If it is connected and both signs occur, use Lemma~\ref{lem:Nuida}(iii), since $v$ has no negative neighbor. In the remaining connected case all edges are positive, since the row at $v$ is nonnegative. Signed elimination then agrees with ordinary simplicial elimination. A noncomplete chordal graph has two nonadjacent simplicial vertices, and the complete case is immediate.

For $j\ne t$, \eqref{eq:signed} gives
$$
 \eps_{tj}=-1\ \Longrightarrow\ j\preceq t,\qquad
 \eps_{tj}=1\ \Longrightarrow\ t\preceq j .
$$
Indeed, substitute the value of $\eps_{tj}$ in \eqref{eq:signed} at $t$ and let the other index vary. Delete $t$. A comparison between surviving vertices persists, but a strict comparison may become an equivalence. In each new equivalence class prescribe a linear extension of the \emph{old} strict order on its members in $P\setminus\{t\}$. Apply induction with these prescriptions. If an old strict comparison remains strict, the induction hypothesis respects it. If it becomes an equivalence, our prescription respects it.

Prepend $t$ to the signed elimination order. If $t\in P$, put, in $P\setminus\{t\}$,
$$
 L=\{a\mid a\prec t\}\cup\{a\mid\eps_{at}=-1\},\qquad
 R'=\{b\mid t\prec b\}\cup\{b\mid\eps_{tb}=1\}.
$$
For $a\in L$ and $b\in R'$ we have $a\preceq t\preceq b$. In fact $a\prec b$. Otherwise $a\sim t\sim b$. The two strict alternatives in the definitions of $L$ and $R'$ are then excluded. Thus $\eps_{at}=-1$ and $\eps_{bt}=1$, impossible whether $a=b$ or $a\sim b$ with $a\ne b$. All members of $L$ therefore precede all members of $R'$. Insert $t$ after $L$ and before $R'$, using the beginning or the end when one of the sets is empty. If $t\notin P$, leave the order on $P$ unchanged. This gives \eqref{eq:order}. Finally, within each original equivalence class we may permute its members in $P$ simultaneously in the two orders. Such permutations fix $v$, preserve all signs and preserve the strict comparisons. This proves the last assertion of Claim~3.

\partproof{Completion of the proof}
Choose the expression in Claim~2. In Claim~3 prescribe that within each equivalence class the members of $P$ with positive parameter precede those with zero parameter. Let $x$ be the first vertex of $\sigma$. Define $\eps'$ by replacing $\eps_{vx}=\eps_{xv}=1$ by zero and keeping all other entries. Put $b_{ij}=q_i+q_j+\eps'_{ij}$ for $i\ne j$ and $b_{ii}=0$. This is precisely the weight obtained by decreasing $m_{vx}$ by one.

We verify that $\pi$ is a signed elimination order for $\eps'$. It suffices to check triples $\{v,x,j\}$. Since $v$ comes last, the left hand side of \eqref{eq:signed} for the first vertex of the triple is
$$
 \begin{cases}
 |\eps_{xj}+\eps_{vj}|&\text{if }j\text{ precedes }x,\\
 |\eps_{xj}-\eps_{vj}|&\text{if }x\text{ precedes }j.
 \end{cases}
$$
If $j\notin P$, then $\eps_{vj}=0$. If $j\in P$ and $j$ precedes $x$, then $\eps_{jx}\ne1$ by \eqref{eq:order} and the choice of $x$. If $j\in P$ and $x$ precedes $j$, then $\eps_{xj}\ne-1$ for the same reason. Thus both bounds hold.

It remains to verify balance of $b$. Only two expressions can decrease. For $j\ne v,x$ they are
$$
 \Delta_v(x,j)=2q_v+\eps_{vj}-\eps_{xj},\qquad
 \Delta_x(v,j)=2q_x+\eps_{xj}-\eps_{vj}.
$$
The first is at least $-1$ by \eqref{eq:norm}, and so is the second if $q_x\ge1$.

Let $q_x=0$ and let $y$ be a negative neighbor of $x$. Before the change, balance gives
$$
 -1+\eps_{xi}-\eps_{yi}\ge-1\qquad(i\ne x,y).
$$
Thus $y\preceq x$. If $y\in P$ and $y\prec x$, then $y$ precedes $x$ in $\sigma$. If $y\in P$ and $y\sim x$, then $m_{xy}=q_y-1>0$ implies $q_y\ge2$, so again $y$ precedes $x$. Both are impossible. Hence $\eps_{xj}\ge0$ for $j\in P\setminus\{x\}$. It follows that $\eps_{xj}-\eps_{vj}\ge-1$ for all $j\ne v,x$, since $\eps_{vj}=0$ for $j\notin P$.

Thus $b$ is balanced and has a signed-eliminable expression. Lemma~\ref{lem:arith}(ii) gives an admissible choice in Definition~\ref{def:rule}\textup{(ii)}. The least admissible neighbor need not be the $x$ just constructed. For every admissible neighbor the decreased weight is free by Lemma~\ref{lem:arith}(i), which allows zero weights. This proves the lemma.
\end{proof}

\subsection{Euler restrictions of graphic multiarrangements}

\begin{lemma}\label{lem:glue}
Let $m$ be free and let $v$ be a nonisolated simplicial vertex of its support $F$. Put $C=N_F[v]$ and let $x\in C\setminus\{v\}$. If decreasing $m_{vx}$ by one preserves the freeness of $m|_C$, then it preserves the freeness of $m$.
\end{lemma}
\begin{proof}
Let $I$ be the vertex set, $J=I\setminus\{v\}$ and $N=C\cap J=N_F(v)$. Put $R=\K[x_i\mid i\in I]$ and $D_U=D(m|_U)\otimes_{\K[x_i\mid i\in U]}R$ for $U\subseteq I$. Since each edge belongs to $F[C]$ or $F[J]$, the sequence
\begin{equation}\label{eq:glue}
 0\longrightarrow D_I\longrightarrow D_C\oplus D_J\xrightarrow{\ \gamma\ } D_N,\qquad
 \gamma(f,g)=f|_N-g|_N
\end{equation}
is exact at $D_I$ and $D_C\oplus D_J$. All four modules are free by Lemma~\ref{lem:local}.

We show that $\gamma$ is surjective. Let $\mathfrak p$ be a prime ideal of height $\htp\mathfrak p\le2$. Put $i\sim j$ if $x_i-x_j\in\mathfrak p$. In $R_{\mathfrak p}$ the differences between distinct classes are units. Thus we can lift a given tuple on $N$ one class at a time. On a class disjoint from $N$ use zero. If it meets $N$ in one vertex, extend the given coefficient constantly on the $C$ side and use zero on the $J$ side. A class with at least two vertices in $N$ has at most one further vertex, since four vertices yield three independent differences. Hence on at least one of the sides $C,J$ its intersection with that side is contained in $N$. Use the prescribed tuple on that side, with the appropriate sign, and zero on the other. This proves surjectivity of $\gamma_{\mathfrak p}$.

If $\coker\gamma\ne0$, take a minimal prime $\mathfrak p$ of its support. At this prime the cokernel is nonzero of finite length, hence has projective dimension $\htp\mathfrak p\ge3$ by the Auslander--Buchsbaum formula. This contradicts the free resolution of length at most two given by \eqref{eq:glue}.

Decreasing $m_{vx}$ enlarges $D_C$ and leaves $D_J,D_N$ unchanged. Thus the new map is also surjective. Its source and target are free, so its kernel is graded free. Indeed a finitely generated graded projective module over $R$ is graded free by lifting a homogeneous basis modulo the homogeneous maximal ideal. The kernel is precisely the required module.
\end{proof}

We recall a splitting criterion of Abe and Yoshinaga \cite[Theorem 0.2]{Split}. Denote projective $s$-space over $\K$ by $\PP^s$ and the twisting sheaf by $\OO(t)$. For a coherent sheaf $\mathcal E$ let $\mathcal E(t)=\mathcal E\otimes\OO(t)$ and write $h^i(\mathcal E(t))=\dim_\K H^i(\PP^s,\mathcal E(t))$. Here $H^i$ denotes sheaf cohomology. We use the same notation on a linear subspace and denote the group of extension classes by $\Ext^1$. A sheaf is reflexive if it is isomorphic to its double dual by the natural map. A sheaf splits if it is a direct sum of line bundles.

\begin{lemma}\label{lem:split}
Let $\K$ be algebraically closed and let $\mathcal E$ be a reflexive sheaf on $\PP^s$, $s\ge3$. If $\mathcal E|_H$ splits for some hyperplane $H$, then $\mathcal E$ splits.
\end{lemma}

We shall use the vanishing
\begin{equation}\label{eq:H1}
 H^1(\PP^s,\OO(t))=0\qquad(s\ge2,\ t\in\Z).
\end{equation}
Write $\widetilde M$ for the sheaf associated with a graded module $M$. If $M$ is a finitely generated reflexive graded module over a polynomial ring in at least two variables, then
$$
 M\simeq\bigoplus_{q\in\Z} H^0(\widetilde M(q))
$$
by the natural map. Indeed the depth of $M$ at the homogeneous maximal ideal is at least two, so the first two local cohomology modules vanish.

Let $e=uv$ with $m_{uv}>0$. Write $m^-$ for the weight obtained by decreasing $m_{uv}$ by one. Denote by $I/e$ the set obtained by identifying $u$ and $v$. The \emph{contraction} $m/e$ on $I/e$ assigns $\kappa(m_{uv},m_{ui},m_{vi})$ to the pair consisting of the identified vertex and $i$. All other weights are unchanged. By Lemma~\ref{lem:euler} and the calculation following it, $m/e$ is the Euler restriction to $x_u=x_v$.

\begin{lemma}\label{lem:defect}
Let $m$ be a weight on $I$, $e=uv$, $m_{uv}>0$, and put $h=|m|-|m/e|$. Then
\begin{equation}\label{eq:defect}
 \delta_e(m)=\binom h2+\Pi(m/e)-\Pi(m)\ge0 .
\end{equation}
The following conditions are equivalent.
\begin{enumerate}[label=\textup{(\roman*)}]
\item Both $m$ and $m^-$ are free.
\item The contraction $m/e$ is free and $\delta_e(m)=0$.
\end{enumerate}
Under either condition the map $\rho$ in \eqref{eq:rho} is surjective.
\end{lemma}
\begin{proof}
If (i) holds, Lemma~\ref{lem:euler} gives the surjectivity of $\rho$ and the freeness of $m/e$. By \eqref{eq:expEuler} and \eqref{eq:Piexp}, $\delta_e(m)=0$. Put $n=|I|$. For $n\le3$ both $m$ and $m^-$ are free by Lemma~\ref{lem:two}, so all assertions follow. We prove the inequality and the converse for $n\ge4$.

We may assume that $\K$ is algebraically closed. Indeed, the extension of scalars to the algebraic closure is faithfully flat and commutes with the kernels defining the modules and with reduction modulo $\alpha:=x_u-x_v$. Thus surjectivity descends. A minimal graded free resolution remains minimal under this extension, so freeness also descends.

Write $I=[n]$, $y_i=x_i-x_n$ for $i<n$, $y_n=0$, $z_0=x_n$ and $R_0=\K[y_1,\ldots,y_{n-1}]$. Then $R=R_0[z_0]$ and
$$
 D(m)=R\,\partial_{z_0}\oplus\bigl(\overline D(m)\otimes_{R_0}R\bigr).
$$
In these coordinates $\partial_{z_0}=\sum_i\partial_i$ is the common translation and $\overline D(m)$ is the module over $R_0$ for the forms $y_i-y_j$ with weights $m_{ij}$. It is reflexive of rank $n-1$ by the argument of Lemma~\ref{lem:local}. We remove just one translation, also when the support is disconnected. Freeness of $D(m)$ is equivalent to that of $\overline D(m)$ by the direct sum and graded base change. Put $\bar R=R_0/(\alpha)$. Since $\alpha=y_u-y_v$ is independent of $z_0$, the Euler map is the direct sum of reduction on the translation summand and extension of scalars of the map
$$
 \bar\rho:\overline D(m)\longrightarrow\overline D(m/e)
$$
whose target is a module over $\bar R$. Its kernel is $\alpha\overline D(m^-)$. It suffices to study $\bar\rho$. We shall use the following observation twice. If $\overline D(m)$ is free and $\bar\rho$ is onto a free $\bar R$-module, its kernel is graded free over $R_0$. In fact the target has projective dimension at most one over $R_0$, so the kernel is projective.

\partproof{The case $n=4$}
Put $\mathcal E=\widetilde{\overline D(m)}$ on $\PP^2$ and let $L$ be the line defined by $\alpha=0$. Since $\mathcal E$ is reflexive on a nonsingular surface, it is locally free. By Lemma~\ref{lem:two}, $\overline D(m/e)$ is free with two exponents $b,c$, possibly zero. Thus $b+c=|m/e|$.

At a closed point of $L$, the forms vanishing there have rank at most two. All other forms are units in the local ring. Removing them commutes with the Euler restriction at that point. Indeed for a codimension two flat through the point all its defining hyperplanes pass through the point. Thus the corresponding rank two calculation of the Euler multiplicity is unchanged. By Lemmas~\ref{lem:two} and \ref{lem:euler} the localized map is surjective. Consequently $\bar\rho$ induces a surjection from $\mathcal E|_L$ onto $\OO_L(-b)\oplus\OO_L(-c)$. Here and below it suffices to check surjectivity at closed points, since the cokernel is coherent.

The determinant of $\mathcal E$ is $\OO(-|m|)$. Indeed the inclusion $\overline D(m)\subseteq R_0^3$ has determinant of order $m_{ij}$ at the prime $(y_i-y_j)$, as is seen by taking $y_i-y_j$ as one coordinate. The order at every other height one prime is zero. The same argument applies in arbitrary dimension. Consequently the kernel of the preceding surjection is a line bundle of degree $-|m|+b+c=-h$. We have an exact sequence
\begin{equation}\label{eq:line}
 0\longrightarrow\OO_L(-h)\longrightarrow\mathcal E|_L
 \longrightarrow\OO_L(-b)\oplus\OO_L(-c)\longrightarrow0 .
\end{equation}

Put $\mathcal E_0=\OO(-h)\oplus\OO(-b)\oplus\OO(-c)$ on $\PP^2$. From the restriction sequence for $L$ and \eqref{eq:line} we have, for $q\in\Z$,
\begin{equation}\label{eq:mon}
 h^0(\mathcal E(q))-h^0(\mathcal E(q-1))
 \le h^0(\mathcal E|_L(q))\le h^0(\mathcal E_0|_L(q)).
\end{equation}
The first inequality follows from the cohomology sequence of
$$
 0\longrightarrow \mathcal E(q-1)\xrightarrow{\ \alpha\ }
 \mathcal E(q)\longrightarrow \mathcal E|_L(q)\longrightarrow0.
$$
The second follows by taking sections in \eqref{eq:line} after twisting by $q$. Neither inequality uses a splitting of \eqref{eq:line}.
By \eqref{eq:H1} the last term equals $h^0(\mathcal E_0(q))-h^0(\mathcal E_0(q-1))$. Hence
$$
 F(q):=h^0(\mathcal E_0(q))-h^0(\mathcal E(q))
$$
is nondecreasing and $F(q)=0$ for $q\ll0$.

In \eqref{eq:Q}, remove the common translation and work over $R_0$. The image of the difference map is unchanged by removal of the translation. Its cokernel sheaf on $\PP^2$ is supported at finitely many points. By the rank two computation in the proof of Lemma~\ref{lem:tau} its length is $\sum_{i<j<s}\tau(m_{ij},m_{js},m_{is})$. For a nonzero linear form $\beta$ and $a>0$,
$$
 \dim_\K(R_0/(\beta^a))_q=\binom{q+2}2-\binom{q-a+2}2=a(q+1)-\binom a2
$$
for $q\gg0$. Additivity of the Hilbert polynomial, with the cokernel length entering with a plus sign, gives for $q\gg0$
$$
\begin{aligned}
 h^0(\mathcal E(q))&=3\binom{q+2}2-|m|(q+1)+\Pi(m),\\
 h^0(\mathcal E_0(q))&=3\binom{q+2}2-|m|(q+1)+\binom h2+\binom b2+\binom c2.
\end{aligned}
$$
By \eqref{eq:Piexp}, $\binom b2+\binom c2=\Pi(m/e)$. Thus $F(q)=\delta_e(m)$ for $q\gg0$, proving \eqref{eq:defect} for $n=4$.

Suppose $\delta_e(m)=0$. Then $F(q)=0$ at both ends of the integer range and hence for every $q$. Thus equality holds in both inequalities of \eqref{eq:mon} for every twist. The first equality gives surjectivity of $H^0(\mathcal E(q))\to H^0(\mathcal E|_L(q))$. By \eqref{eq:line} the kernel on sections of the map to $H^0(\OO_L(q-b)\oplus\OO_L(q-c))$ has dimension $h^0(\OO_L(q-h))$. The second equality therefore gives surjectivity onto that direct sum.

Lift the two standard sections of the quotient in their respective degrees $b,c$ to $\mathcal E|_L$. Their lifts give a right inverse in \eqref{eq:line}. Together with the inclusion of $\OO_L(-h)$ they give an isomorphism $\mathcal E_0|_L\to\mathcal E|_L$. Lift the three sections in degrees $h,b,c$ to $\mathcal E$. The resulting map $\mathcal E_0\to\mathcal E$ has determinant a section of $\OO_{\PP^2}$ nonzero on $L$, since the two determinants have the same degree. This section is a nonzero constant. Hence $\mathcal E\simeq\mathcal E_0$.

Taking sections of all twists recovers $\overline D(m)$ over $R_0$ and $\overline D(m/e)$ over $\bar R$, by reflexivity. The maps on sections are induced by $\bar\rho$. We obtain the freeness of $\overline D(m)$ and the surjectivity of $\bar\rho$. The observation on its kernel now proves (i).

\partproof{The inequality for arbitrary $n$}
Let $d=m_{uv}$, $I'=I\setminus\{u,v\}$ and, for $i\in I'$, set
$$
 a_i=m_{ui},\quad b_i=m_{vi},\quad
 \mu_i=\kappa(d,a_i,b_i),\quad\eta_i=a_i+b_i-\mu_i .
$$
Then $\eta_i\ge0$ and $h=d+\sum_{i\in I'}\eta_i$. On $\{u,v,i\}$ the two exponents after removing the translation are $d+\eta_i$ and $\mu_i$ by Lemmas~\ref{lem:two} and \ref{lem:euler}. Hence \eqref{eq:Piexp} gives
\begin{equation}\label{eq:oneoutside}
 \binom{d+\eta_i}2+\binom{\mu_i}2
 =\binom d2+\binom{a_i}2+\binom{b_i}2+\tau(d,a_i,b_i).
\end{equation}
Substitute
$$
 \binom h2=\binom d2+
 \sum_{i\in I'}\left\{\binom{d+\eta_i}2-\binom d2\right\}
 +\sum_{\substack{i<j\\i,j\in I'}}\eta_i\eta_j
$$
in \eqref{eq:defect}. All terms involving only vertices of $I'$ cancel. The terms involving just one vertex of $I'$ cancel by \eqref{eq:oneoutside}. Thus
\begin{equation}\label{eq:four}
 \delta_e(m)=\sum_{\substack{i<j\\ i,j\in I'}}
 \bigl[\eta_i\eta_j+\tau(\mu_i,\mu_j,m_{ij})-\tau(a_i,a_j,m_{ij})-\tau(b_i,b_j,m_{ij})\bigr].
\end{equation}
For fixed $i,j$ the summand in \eqref{eq:four} is $\delta_e(m|_{\{u,v,i,j\}})$, by the same calculation on four vertices. Thus \eqref{eq:defect} follows from the case $n=4$. If $\delta_e(m)=0$, each of these summands vanishes. Applying \eqref{eq:four} on $U$ we obtain $\delta_e(m|_U)=0$ for every $U\supseteq\{u,v\}$.

\partproof{The converse for $n\ge5$}
Suppose $m/e$ is free and $\delta_e(m)=0$. We use induction on $n$, the cases $n\le4$ having been proved. Put $\mathcal E=\widetilde{\overline D(m)}$ on $\PP^{n-2}$ and let $H$ be the hyperplane $\alpha=0$.

We show that $\mathcal E$ is locally free along $H$ and that the Euler map is surjective there. Take a closed point of $H$ and choose a representative with $x_n=0$. Partition $I$ according to equality of the coordinates at this point. There are at least two classes, since the representative is nonzero. Let $W$ be the class containing $u,v$. We have
$$
 (m|_W)/e=(m/e)|_{W/e},\qquad \delta_e(m|_W)=0.
$$
The contracted weight on $W/e$ is free by Lemma~\ref{lem:local}. Since $|W|<n$, induction gives freeness before and after the decrease on $W$ and surjectivity of its Euler map. The multiplicity on any other class is induced from $m/e$, hence is free.

To see the local decomposition explicitly, take the class $B_0$ containing $n$ and one representative $r_B$ of each class $B$, with $r_{B_0}=n$. The forms
$$
 y_i-y_{r_B}\quad (i\in B\setminus\{r_B\}),\qquad
 y_{r_B}\quad(B\ne B_0)
$$
are a system of $n-1$ linear coordinates, where the first family ranges over all classes. We may choose the representative of $W$ to survive the identification of $u$ and $v$, relabeling the identified vertex if necessary. Differences between classes are units at the point. Within each class the logarithmic conditions depend only on its first family of coordinates. After localization the module is therefore a direct sum of the corresponding modules with one translation removed in each class, extended to the local ring, and free summands for the representatives. The map on the $W$ summand is its Euler map. On the other summands it is reduction modulo $\alpha$. The equality of Euler multiplicities follows also from the formula for $\kappa$, which uses just $u,v$ and one further index. Hence $\mathcal E$ is locally free along $H$ and $\bar\rho$ is surjective there.

The induced map on $H$ is a surjection of vector bundles with rank difference one. Its kernel has degree $-|m|+|m/e|=-h$ by the determinant computation above. Since every line bundle on $H$ is a twist of $\OO_H$, we obtain
\begin{equation}\label{eq:hyper}
 0\longrightarrow\OO_H(-h)\longrightarrow\mathcal E|_H
 \longrightarrow\widetilde{\overline D(m/e)}\longrightarrow0 .
\end{equation}

Write the last nonzero term as $\bigoplus_\beta\OO_H(-d_\beta)$. Since $\dim H=n-3\ge2$, its summands satisfy
$$
 \Ext^1_H(\OO_H(-d_\beta),\OO_H(-h))=H^1(H,\OO_H(d_\beta-h))=0
$$
by \eqref{eq:H1}. Hence \eqref{eq:hyper} splits. Since $n-2\ge3$, Lemma~\ref{lem:split} implies that $\mathcal E$ splits. Taking sections of all twists shows that $\overline D(m)$ is free.

Finally $H^1(\mathcal E(q-1))=0$ for every $q$ by \eqref{eq:H1}. Thus the map on sections to $H^0(\mathcal E|_H(q))$ is surjective. Compose with the projection in the split sequence \eqref{eq:hyper} and take the direct sum over all $q$. The resulting map is $\bar\rho$, so it is surjective. The observation on the kernel proves that $\overline D(m^-)$ is free. This completes the induction.
\end{proof}

By \eqref{eq:piSig} an equivalent expression for the difference in \eqref{eq:defect} is
$$
 \delta_e(m)=\sigma_2(m)-\sigma_2(m/e)-h|m/e|.
$$
For comparison, the hyperplane of $e=uv$ is locally heavy in the sense of Abe and K\"uhne \cite{AK} if $m_{uv}\ge m_{ui}+m_{vi}$ whenever both terms on the right are positive. Then $\kappa(m_{uv},m_{ui},m_{vi})=m_{ui}+m_{vi}$ for every $i\ne u,v$, and $h=m_{uv}$. The inequality becomes that of \cite[Theorem 1.3]{AK}. Lemma~\ref{lem:defect} allows an arbitrary edge of positive multiplicity and tests the simultaneous freeness of the original multiarrangement and its deletion.

\subsection{Proofs of Theorem~\ref{thm:graphic} and Corollary~\ref{cor:ind}}

\begin{proof}[Proof of Theorem~\ref{thm:graphic}]
Let $m$ be free. If the support $F$ has an edge, then it has a nonisolated simplicial vertex by Lemma~\ref{lem:local}. Fix any such $v$. The restriction to $C=N_F[v]$ is a free positive multiplicity on a complete graph. Lemma~\ref{lem:prescribed} supplies $x\in N_F(v)$ as in Definition~\ref{def:rule}. Decreasing $m_{vx}$ by one preserves freeness on $C$ and hence on $F$ by Lemma~\ref{lem:glue}.

Since $\kappa(d,0,b)=b$, the weight in \eqref{eq:update} is the Euler restriction $m/e$ for $e=vx$. Lemma~\ref{lem:defect} gives freeness of $m/e$ and $\delta_e(m)=0$. In particular we may always take the least vertices specified in Definition~\ref{def:rule}. Each step removes one vertex. Hence the procedure succeeds and at every step
\begin{equation}\label{eq:drop}
 \binom{h_t}2=\Pi(m^{(t-1)})-\Pi(m^{(t)}).
\end{equation}
Summing gives \eqref{eq:graph}, since $\Pi(m^{(T)})=0$.

Conversely, suppose that the procedure succeeds. Denote the edge at step $t$ by $e_t$ and put $\delta_t=\delta_{e_t}(m^{(t-1)})$. Summing \eqref{eq:defect}, we obtain
\begin{equation}\label{eq:sum}
 \sum_{t=1}^T\binom{h_t}2-\Pi(m)=\sum_{t=1}^T\delta_t\ge0 .
\end{equation}
If \eqref{eq:graph} holds, then $\delta_t=0$ for every $t$. The last weight is free. Applying Lemma~\ref{lem:defect} in reverse order gives freeness of every $m^{(t)}$, including $m^{(0)}=m$.

The support at a contraction is obtained by deleting $v$. Indeed only pairs within the clique $N_F(v)$ can change, and $\kappa(d,a,b)\ge\max\{a,b\}$. The neighbors of $v$ form a nonempty clique. The number of components is therefore unchanged. Thus $|I|-T=c(F)$. The terminal exponents are $c(F)$ zeros. At each step \eqref{eq:expEuler} gives
$$
 \exp(m^{(t-1)})=\{h_t\}\uplus\exp(m^{(t)}).
$$
This proves \eqref{eq:graphexp}.
\end{proof}

\begin{proof}[Proof of Corollary~\ref{cor:ind}]
Inductive freeness implies freeness by the addition theorem \cite[Theorem 0.7]{ATW}. Suppose conversely that $m$ is free. We use induction on $|m|$. The assertion is clear if $|m|=0$. Otherwise the first step in the preceding proof gives an edge $e=uv$ for which $m^-$ and $m/e$ are both free. Both are graphic multiarrangements. Since $\kappa(d,a,b)\le a+b$, we have
$$
 |m^-|=|m|-1,\qquad |m/e|\le |m|-m_{uv}<|m|.
$$
They are therefore inductively free. With $h=|m|-|m/e|$ we have
$$
 \exp(m^-)=\{h-1\}\uplus\exp(m/e)
$$
by \eqref{eq:expEuler}. This gives the required inclusion of multisets, even when $h=1$. Thus $m$ is inductively free.
\end{proof}

\subsection{Proof of Theorem~\ref{thm:main}}

\begin{proof}
By Lemma~\ref{lem:tau} the cone is free if and only if $m$ is free and equality holds in \eqref{eq:N} for every triple. In particular freeness implies that the procedure succeeds. Suppose it succeeds and let $B$ denote the right hand side of \eqref{eq:main}. By \eqref{eq:Pi} and \eqref{eq:sum},
\begin{equation}\label{eq:telescope}
 \sum_{t=1}^T\binom{h_t}2-B
 =\sum_{t=1}^T\delta_t+\sum_{i<j<h}\bigl[\tau(m_{ij},m_{jh},m_{ih})-N_{ijh}\bigr].
\end{equation}
All summands on the right are nonnegative. The first sum vanishes precisely when $m$ is free, by Theorem~\ref{thm:graphic}. The second vanishes precisely when equality holds in \eqref{eq:N} for every triple. This proves the criterion. The assertion on the exponents follows from Lemma~\ref{lem:b2}(i).
\end{proof}

\subsection{Examples}\label{sec:examples}
The examples below concern the numerical condition \eqref{eq:graph}, the choice of the contracted edge, and the positions of the hyperplanes, respectively.

\begin{example}\label{ex:4}
Let $\ell=4$.
\begin{enumerate}[label=\textup{(\arabic*)}]
\item In the order $12,13,14,23,24,34$ take
$$
 m=(0,1,2,1,2,1).
$$
The support is chordal, and both maximal cliques have free induced multiplicities. The contractions $1\to3$, $2\to3$, $3\to4$ give total weights $7,5,2,0$. Thus
$$
 \sum_t\binom{h_t}2=5,\qquad \Pi(m)=2+\tau(1,2,1)+\tau(1,2,1)=4.
$$
Although the procedure succeeds, $m$ is not free. Decrease $m_{14}$ by one. Now $(h_1,h_2,h_3)=(2,2,2)$ and $\Pi(m)=3$ for the new weight. It is free with exponents $\{0,2,2,2\}$.
\item Let $\Sigma_{13}=\Sigma_{23}=\{0,1\}$ and $\Sigma_{ij}=\{0\}$ otherwise. The vertex $4$ is free. By Definition~\ref{def:rule} we have
$$
 1\longrightarrow4,\quad 2\longrightarrow3,\quad 3\longrightarrow4,
 \qquad (|m^{(t)}|)_{t=0}^3=(8,5,2,0).
$$
Thus
$$
 (h_1,h_2,h_3)=(3,3,2),\quad (N_{123},N_{124},N_{134},N_{234})=(2,1,1,1).
$$
Both sides of \eqref{eq:main} are seven. Thus $\cA\mathcal D(\Sigma)$ is free. If one contracts $12$ first, the differences are $4,2,2$, giving eight on the left of \eqref{eq:main}. Indeed $\delta_{12}(m)=1$. Here $12$ is not the edge prescribed by Definition~\ref{def:rule}.
\item Put
$$
 \begin{array}{c|cccccc}
 ij&12&13&14&23&24&34\\ \hline
 \Sigma_{ij}&\{-1,1\}&\{0,2\}&\varnothing&\{1\}&\{0\}&\{-1\}
 \end{array}.
$$
Then $(h_1,h_2,h_3)=(3,2,2)$ and $(N_{123},N_{124},N_{134},N_{234})=(2,0,0,1)$. The two sides of \eqref{eq:main} are both five. Hence $\cA\mathcal D(\Sigma)$ is free. Replace $\Sigma_{13}$ by $\{0,1\}$. The weight is unchanged, but $N_{123}$ drops to one and the right hand side of \eqref{eq:main} to four. The new cone is not free.
\end{enumerate}
\end{example}

\section{Subarrangements of the extended Shi arrangement}\label{sec:shi}

\subsection{The layers}

For a graph $G$ on $[\ell]$ and $r\in\K$ put $\A_r(G)=\{H_{ij}(r)\mid i<j,\ ij\in E(G)\}$. Let $k\ge1$ and $J_k=[1-k,k]$. The extended Shi arrangement and the cone over an arbitrary subarrangement are, respectively,
$$
 \Shi_k=\bigcup_{r\in J_k}\A_r(K_\ell),\qquad
 D_k(\G)=\cA\left(\bigcup_{r\in J_k}\A_r(G_r)\right),
$$
where $\G=(G_r)_{r\in J_k}$ is a family of graphs on $[\ell]$. Put $F_k=\bigcup_{r\in J_k}G_r$. Let $\lambda^r_{ij}$ be $1$ if $r\in J_k$ and $ij\in E(G_r)$, and $0$ otherwise. Thus $\Sigma_{ij}=\{r\in J_k\mid\lambda^r_{ij}=1\}$ and $m_{ij}=|\Sigma_{ij}|$. The sets $\Sigma_{ij}$ may have gaps or be empty.

\begin{corollary}\label{cor:exp}
The cone $D_k(\G)$ is free if and only if the procedure of Definition~\ref{def:rule} succeeds for $m$ and
$$
 \sum_{t=1}^T\binom{h_t}2
 =\sum_{i<j}\binom{m_{ij}}2+
 \sum_{i<j<h}\sum_{r,s\in J_k}\lambda^r_{ij}\lambda^s_{jh}\lambda^{r+s}_{ih}.
$$
In this case $T=\ell-c(F_k)$ and
\begin{equation}\label{eq:exp}
 \exp D_k(\G)=\{0^{c(F_k)},1\}\uplus\{h_1,\ldots,h_T\}.
\end{equation}
\end{corollary}
\begin{proof}
The inner sum is $N_{ijh}$. Apply Theorems~\ref{thm:graphic} and \ref{thm:main}.
\end{proof}

Conversely, every deformation with integral translates occurs in this way, since some $J_k$ contains the union of the sets $\Sigma_{ij}$. We give two specializations.

\partproof{The zero layer} Let $G_0=G$ and all other layers be empty. Every simplicial vertex is a free vertex. Since $\kappa(1,1,1)=1$, each contraction simply deletes a nonisolated simplicial vertex, and $h_t$ is its degree at the time of deletion. Thus the procedure succeeds precisely when $G$ is chordal. Each triangle is counted once at its first deletion, so $\sum_t\binom{h_t}2$ is the number of triangles, as required in Corollary~\ref{cor:exp}. Removing the exponent $1$ of the factor $\{z=0\}$ in \eqref{eq:exp} gives the usual exponents of $\A_0(G)$.

\partproof{All layers} Take $G_r=K_\ell$ for every $r$. The midpoint of $J_k$ is $1/2$. The interval count in Lemma~\ref{lem:unbalanced} gives $N_{ijh}=\tau(2k,2k,2k)=3k^2$, whence
\begin{equation}\label{eq:full}
 \binom\ell2\binom{2k}2+3k^2\binom\ell3=(\ell-1)\binom{k\ell}2.
\end{equation}
To calculate $h_t$, write $m_{ij}=q_i+q_j$ with $q_i=k$ initially. The initial weight is free by Lemma~\ref{lem:ANN} with $a=0$ and $\eps=0$. Hence the procedure succeeds by Theorem~\ref{thm:graphic}. Since
$$
 \kappa(q_u+q_v,q_u+q_i,q_v+q_i)=q_u+q_v+q_i,
$$
contracting $uv$ replaces $q_u,q_v$ by their sum. With $s$ vertices left the total weight is $(s-1)\sum_i q_i=(s-1)k\ell$. Thus $h_t=k\ell$ at every step. By \eqref{eq:full} and Corollary~\ref{cor:exp} the cone is free with
\begin{equation}\label{eq:fullExp}
 \exp(\cA\Shi_k)=\{0,1,(k\ell)^{\ell-1}\}.
\end{equation}
We recover the affine exponents of \cite[Corollary 3.4]{Ath} by removing $1$. Passing to the essential cone removes $0$.

\subsection{The braid and Linial arrangements}

The arrangement $\Shi_1$ introduced by Shi \cite{Shi} is the union of $\Braid(\ell)=\A_0(K_\ell)$ and $\Lin(\ell)=\A_1(K_\ell)$. For a graph $G$ on $[\ell]$ consider
$$
 \B(G)=\Braid(\ell)\cup\A_1(G),\qquad
 \LL(G)=\Lin(\ell)\cup\A_0(G).
$$
Write $\overline G$ for the complement of $G$ and $g_{ij}$ for the indicator of $ij\in E(G)$. The two cones have the same Ziegler multiplicity $m_{ij}=1+g_{ij}=2+\eps_{ij}$ at infinity, where $\eps_{ij}=-1$ on $E(\overline G)$ and $\eps_{ij}=0$ otherwise. Signed elimination for a graph with only negative edges is ordinary simplicial elimination. Thus $m$ is free if and only if $\overline G$ is chordal by Lemma~\ref{lem:ANN}.

For $i<j<h$ set $(a,b,c)=(g_{ij},g_{jh},g_{ih})$. Write $N_{\B}$ and $N_{\LL}$ for the two counts $N_{ijh}$. The sums $0+0=0$, $1+0=1$ and $0+1=1$ give
$$
 N_{\B}=1+c(a+b),\qquad N_{\LL}=a+b+abc.
$$
By \eqref{eq:Pi}, $\tau_0:=\tau(1+a,1+b,1+c)=\max\{1,a+b+c\}$. Hence
$$
 \tau_0-N_{\B}=ab(1-c),\qquad
 \tau_0-N_{\LL}=
 \begin{cases}
 (1-a)(1-b)&\text{if }c=0,\\
 1-ab&\text{if }c=1.
 \end{cases}
$$
The first equality and Theorem~\ref{thm:main} give the following result.

\begin{corollary}\label{cor:B}
The arrangement $\cA\B(G)$ is free if and only if $\overline G$ is chordal and
\begin{equation}\label{eq:trans}
 ij,jh\in E(G)\ \Longrightarrow\ ih\in E(G)\qquad(1\le i<j<h\le\ell).
\end{equation}
\end{corollary}

Athanasiadis \cite[Theorem 4.1]{Ath} also proved inductive freeness in this case. His conditions are transitivity, with each $ij$ directed from $j$ to $i$ for $i<j$, and the absence of an induced pair of disjoint edges. The latter excludes induced four-cycles in $\overline G$. Under \eqref{eq:trans} longer induced cycles are impossible as well. Indeed, on such a cycle each vertex has a consecutive block of neighbors in $G$. Successive members of the block are nonadjacent in $G$, so transitivity makes the vertex a source or a sink in the induced orientation. Thus the complement of the cycle is bipartite. For length five this complement is a five-cycle, and for length at least six the vertices in positions $1,3,5$ form a triangle.

By Theorem~\ref{thm:main} and the formula for $\tau_0-N_{\LL}$, the cone $\cA\LL(G)$ is free if and only if $\overline G$ is chordal and the following holds for all $i<j<h$.
\begin{equation}\label{eq:Lin}
 \bigl(ij\in E(G)\ \text{or}\ jh\in E(G)\bigr)
 \quad\text{and}\quad
 \bigl(ih\in E(G)\ \Longrightarrow\ ij,jh\in E(G)\bigr).
\end{equation}
We recover the classification of Wang and Jiang \cite[Theorem 3]{WJ}.

\begin{corollary}\label{cor:L}
Let $\ell\ge3$. Let $[1,p]$ and $[q,\ell]$ be the largest initial and final intervals, respectively, inducing cliques of $G$. Then $\cA\LL(G)$ is free if and only if
\begin{equation}\label{eq:WJ}
 E(G)=E(K_{[1,p]})\cup E(K_{[q,\ell]})\cup E(K_{[2,\ell-1]}),
 \qquad q\le p+1 .
\end{equation}
When \eqref{eq:WJ} holds and $G\ne K_\ell$,
\begin{equation}\label{eq:WJexp}
 \exp(\cA\LL(G))=\{0,1,(\ell-1)^{\ell+q-p-2},\ell^{p-q+1}\}.
\end{equation}
For $G=K_\ell$ we have $(p,q)=(\ell,1)$ and the exponents are $\{0,1,\ell^{\ell-1}\}$.
\end{corollary}
\begin{proof}
Suppose the cone is free. If $ij$ is missing for $1<i<j<\ell$, then \eqref{eq:Lin} gives $1i,j\ell\in E(G)$ and $1j,i\ell,1\ell\notin E(G)$. Thus $1,j,i,\ell,1$ is an induced four-cycle in $\overline G$. Hence $[2,\ell-1]$ is a clique. By the second condition in \eqref{eq:Lin} the neighbors of $1$ and $\ell$ form initial and final intervals, respectively. If $1\ell$ is present, $G=K_\ell$. Otherwise these intervals are $[2,p]$ and $[q,\ell-1]$. The first condition on $(1,j,\ell)$ now gives $q\le p+1$.

Conversely the interval cliques in \eqref{eq:WJ} give the second condition in \eqref{eq:Lin}. The interior clique gives the first except on $(1,j,\ell)$, where it follows from $q\le p+1$. If $G\ne K_\ell$, the missing edges are $1j$ for $j>p$ and $i\ell$ for $i<q$, counting $1\ell$ only once. No interior vertex is joined to both endpoints in $\overline G$. Thus $\overline G$ is a forest with $f=\ell+q-p-2$ edges. Among the first $\ell-1$ vertices of a perfect elimination order, $f$ have one later neighbor and $\ell-1-f=p-q+1$ have none. Lemma~\ref{lem:ANN} gives one zero exponent, $f$ copies of $\ell-1$ and $\ell-1-f$ copies of $\ell$. By Lemma~\ref{lem:b2}(i) we obtain \eqref{eq:WJexp}. For $K_\ell$ use \eqref{eq:fullExp}.
\end{proof}

For $\ell=2$ the exponents are $\{0,1,1+g_{12}\}$ for either choice of $G$. For $\ell\ge3$ the cones in \eqref{eq:WJ} are the arrangements $\A[p,q]$ of Gao, Liao and Pan, with $(p,q)=(\ell,1)$ or $2\le q\le p+1\le\ell$. In \cite[Theorem 3.5]{GLP} they construct a homogeneous basis of $D_0(\A[p,q])=\{\theta\in D(\A[p,q])\mid\theta(z)=0\}$. Adjoining the Euler derivation $\sum_i x_i\partial_i+z\partial_z$ gives a basis of $D(\A[p,q])$ with the exponents in Corollary~\ref{cor:L}.

\subsection{Adding and deleting boundary hyperplanes}

Let $G$ be a graph on $[\ell]$ with the given labeling. For $k\ge1$ put
$$
 \B_k^+(G)=\Shi_k\cup\A_{-k}(G),\qquad
 \B_k^-(G)=\Shi_k\setminus\A_k(G).
$$
Then $\B_k^-(G)\subseteq\Shi_k$ and $\B_k^+(G)\subseteq\Shi_{k+1}$. For $G=K_\ell$, $\B_k^+(G)$ is the extended Catalan arrangement with layers $[-k,k]$.

\begin{corollary}\label{cor:boundary}
Let $\sigma=+1$ or $-1$ and write $\B_k^\sigma(G)$ for $\B_k^+(G)$ or $\B_k^-(G)$, respectively. The cone $\cA\B_k^\sigma(G)$ is free if and only if $G$ is chordal and
$$
 ih\in E(G)\ \Longrightarrow\ \bigl(ij\in E(G)\ \text{or}\ jh\in E(G)\bigr)
 \qquad (i<j<h).
$$
In this case let $u_1,\ldots,u_\ell$ be a perfect elimination order of $G$ and let $d_t$ be the number of neighbors of $u_t$ among $u_{t+1},\ldots,u_\ell$. Then
$$
 \exp(\cA\B_k^\sigma(G))=\{0,1\}\uplus
 \{k\ell+\sigma d_t\mid 1\le t\le\ell-1\}.
$$
\end{corollary}
\begin{proof}
The multiplicities of the Ziegler restriction are $2k+\sigma g_{ij}$. By Lemma~\ref{lem:ANN} this restriction is free if and only if $G$ is chordal. For $i<j<h$ write $(a,b,c)=(g_{ij},g_{jh},g_{ih})$ and let $N^\sigma$ denote $N_{ijh}$ for $\B_k^\sigma(G)$. We have
\begin{equation}\label{eq:boundary}
\begin{aligned}
 N^\sigma&=3k^2+\sigma k(a+b+c)-c+ac+bc,\\
 \tau(2k+\sigma a,2k+\sigma b,2k+\sigma c)
 &=3k^2+\sigma k(a+b+c)+abc .
\end{aligned}
\end{equation}
Indeed, in $r+s=t$ adding the value $-k$ for $r$ or $s$ gives $k$ solutions with the other two entries in $J_k$. Adding it for $t$ gives $k-1$ such solutions. The two further possibilities are $-k+0=0+(-k)=-k$. For the deletion, there are $k$ solutions with $r=k$, $k$ with $s=k$ and $k+1$ with $t=k$. The overlaps are $k+0=0+k=k$. This gives the first equality. The second follows from \eqref{eq:Pi} for $a+b+c=0,1,2,3$.

For either sign, \eqref{eq:boundary} gives
$$
 \tau(2k+\sigma a,2k+\sigma b,2k+\sigma c)-N^\sigma=c(1-a)(1-b).
$$
Thus the equivalence follows from Lemma~\ref{lem:tau}. The assertion on exponents follows from Lemmas~\ref{lem:ANN} and \ref{lem:b2}(i).
\end{proof}

After essentialization Corollary~\ref{cor:boundary} is the type $A$ case of Yoshinaga \cite[Theorem 5.1]{Y}, including the exponents for both signs. Abe and Terao \cite[Theorem 1.6]{AT} relate the two signs for arbitrary subsets of positive roots. For the criterion in irreducible crystallographic root systems see Abe and Tran \cite[Theorem 1.8]{ATran}. Here the labeling is fixed. By \cite[Corollary 5.4]{ATran} a graph admits such a labeling if and only if it is an interval graph.


\begin{thebibliography}{99}
\small
\setlength{\itemsep}{5pt}

\bibitem{AD} T. Abe and G. Denham, Deletion-restriction for logarithmic forms on multiarrangements, \emph{Adv. in Appl. Math.} \textbf{179} (2026), 103114. \doi{10.1016/j.aam.2026.103114}. 

\bibitem{AK} T. Abe and L. K\"uhne, Locally heavy hyperplanes in multiarrangements, \emph{J. Pure Appl. Algebra} \textbf{226} (2022), 106791. \doi{10.1016/j.jpaa.2021.106791}. 

\bibitem{ANN} T. Abe, K. Nuida and Y. Numata, Signed-eliminable graphs and free multiplicities on the braid arrangement, \emph{J. Lond. Math. Soc.} (2) \textbf{80} (2009), 121--134. \doi{10.1112/jlms/jdp019}. Corrected Theorem 0.3 and proof in \preprint{0712.4110v3}, Appendix A.

\bibitem{AT} T. Abe and H. Terao, Free filtrations of affine Weyl arrangements and the ideal-Shi arrangements, \emph{J. Algebraic Combin.} \textbf{43} (2016), 33--44. \doi{10.1007/s10801-015-0624-z}. 


\bibitem{ATran} T. Abe and T. N. Tran, Worpitzky-compatible sets and the freeness of arrangements between Shi and Catalan, \emph{Ann. Sc. Norm. Super. Pisa Cl. Sci.}, published online May 30, 2025. \doi{10.2422/2036-2145.202406_014}. 

\bibitem{ATWpoly} T. Abe, H. Terao and M. Wakefield, The characteristic polynomial of a multiarrangement, \emph{Adv. Math.} \textbf{215} (2007), 825--838. \doi{10.1016/j.aim.2007.04.019}. 

\bibitem{ATW} T. Abe, H. Terao and M. Wakefield, The Euler multiplicity and addition-deletion theorems for multiarrangements, \emph{J. Lond. Math. Soc.} (2) \textbf{77} (2008), 335--348. \doi{10.1112/jlms/jdm110}. 

\bibitem{AY} T. Abe and M. Yoshinaga, Free arrangements and coefficients of characteristic polynomials, \emph{Math. Z.} \textbf{275} (2013), 911--919. \doi{10.1007/s00209-013-1165-6}. 

\bibitem{Split} T. Abe and M. Yoshinaga, Splitting criterion for reflexive sheaves, \emph{Proc. Amer. Math. Soc.} \textbf{136} (2008), 1887--1891. \doi{10.1090/S0002-9939-08-09367-2}. 

\bibitem{Ath} C. A. Athanasiadis, On free deformations of the braid arrangement, \emph{European J. Combin.} \textbf{19} (1998), 7--18. \doi{10.1006/eujc.1997.0149}.
\bibitem{CR} H. Conrad and G. R\"ohrle, Inductively free multiderivations of braid arrangements, \emph{Ann. Comb.} \textbf{20} (2016), 719--735. \doi{10.1007/s00026-016-0335-8}. 

\bibitem{DPS} M. DiPasquale, Generalized splines and graphic arrangements, \emph{J. Algebraic Combin.} \textbf{45} (2017), 171--189. \doi{10.1007/s10801-016-0704-8}. 

\bibitem{DP} M. DiPasquale, Inequalities for free multi-braid arrangements, \emph{Proc. Japan Acad. Ser. A Math. Sci.} \textbf{94} (2018), 36--41. \doi{10.3792/pjaa.94.36}. 

\bibitem{DFMS} M. DiPasquale, C. A. Francisco, J. Mermin and J. Schweig, Free and non-free multiplicities on the $A_3$ arrangement, \emph{J. Algebra} \textbf{544} (2020), 498--532. \doi{10.1016/j.jalgebra.2019.10.029}. 

\bibitem{ER} P. H. Edelman and V. Reiner, Free hyperplane arrangements between $A_{n-1}$ and $B_n$, \emph{Math. Z.} \textbf{215} (1994), 347--365. \doi{10.1007/BF02571719}.

\bibitem{GLP} R. Gao, S. Liao and X. Pan, Explicit bases for all free cones over Linial--Shi intermediate arrangements of type $A_{\ell-1}$, preprint, 2026. \preprint{2612.09575}.

\bibitem{LWZ} W. Liang, S. Wang and Y. Zhou, Nice partitions, supersolvability, and freeness in deformations of graphic arrangements, preprint, 2026. \preprint{2609.39407}.

\bibitem{MRW} P. M\"ucksch, G. R\"ohrle and S. Wiesner, Free multiderivations of connected subgraph arrangements, \emph{Ann. Sc. Norm. Super. Pisa Cl. Sci.}, published online January 19, 2026. \doi{10.2422/2036-2145.202407_003}. 


\bibitem{Nuida} K. Nuida, A characterization of signed graphs with generalized perfect elimination orderings, \emph{Discrete Math.} \textbf{310} (2010), 819--831. \doi{10.1016/j.disc.2009.09.019}. 


\bibitem{OT} P. Orlik and H. Terao, \emph{Arrangements of Hyperplanes}, Grundlehren der mathematischen Wissenschaften, vol.~300, Springer, Berlin, 1992. \doi{10.1007/978-3-662-02772-1}.

\bibitem{Shi} J.-Y. Shi, \emph{The Kazhdan--Lusztig Cells in Certain Affine Weyl Groups}, Lecture Notes in Math., vol.~1179, Springer, Berlin, 1986. \doi{10.1007/BFb0074968}.
\bibitem{Stanley} R. P. Stanley, Supersolvable lattices, \emph{Algebra Universalis} \textbf{2} (1972), 197--217. \newline\doi{10.1007/BF02945028}.
\bibitem{STT} D. Suyama, M. Torielli and S. Tsujie, Freeness of hyperplane arrangements associated with gain graphs, \emph{Osaka J. Math.}, to appear. \preprint{2403.08304}.
\bibitem{Wak} A. Wakamiko, On the exponents of 2-multiarrangements, \emph{Tokyo J. Math.} \textbf{30} (2007), 99--116. \doi{10.3836/tjm/1184963649}.
\bibitem{WJ} Z. Wang and G. Jiang, Free subarrangements of Shi arrangements, \emph{Graphs Combin.} \textbf{38} (2022), Article 59. \doi{10.1007/s00373-021-02399-2}.
\bibitem{Y} M. Yoshinaga, On the extendability of free multiarrangements, in \emph{Arrangements, Local Systems and Singularities}, Progr. Math., vol.~283, Birkh\"auser, Basel, 2010, 273--281. \newline\doi{10.1007/978-3-0346-0209-9_11}. \preprint{0710.5044}.
\bibitem{Ziegler} G. M. Ziegler, Multiarrangements of hyperplanes and their freeness, in \emph{Singularities}, Contemp. Math. \textbf{90}, Amer. Math. Soc., Providence, 1989, 345--359. \doi{10.1090/conm/090/1000610}.
\end{thebibliography}
\end{document}